\documentclass[onefignum,onetabnum]{siamart251216}
\usepackage[utf8]{inputenc}
\usepackage{amsmath,amssymb,mathtools}
\usepackage{enumitem}
\numberwithin{equation}{section}
\newsiamremark{remark}{Remark}
\newcommand{\X}{\mathcal X}\newcommand{\M}{{\mathcal M_\nu}}\newcommand{\Hc}{\mathcal H}\newcommand{\G}{\mathcal A_\nu}\newcommand{\Am}{\mathcal A_m}
\newcommand{\R}{\mathbb R}\newcommand{\Lop}{\mathcal L}\newcommand{\norm}[1]{\left\|#1\right\|}\newcommand{\ip}[2]{\left(#1,#2\right)}
\newcommand{\esssup}{\operatorname*{ess\,sup}}\newcommand{\Imop}{\operatorname{Im}}\newcommand{\Reop}{\operatorname{Re}}
\allowdisplaybreaks[2]
\headers{Two-sided decay transfer and saturation}{G. J.-M. Bomisso}
\title{Two-Sided Decay Transfer and Saturation in Abstract Second-Order Systems with Completely Monotone Memory}
\author{Gossrin Jean-Marc Bomisso\thanks{Universit\'e Nangui Abrogoua, UFR Sciences Fondamentales et Appliqu\'ees, Abidjan, C\^ote d'Ivoire (\email{bogojm@yahoo.fr}).}}
\begin{document}
\maketitle
\begin{abstract}
We study abstract second-order systems with non-tempered completely monotone memory and bounded memory observation. The distribution function of the diffusive measure is regularly varying at zero with index $\alpha>0$. We characterize two-sided decay transfer from weighted initial-memory spaces to the energy space by two mechanical conditions. These are uniform high-frequency resolvent control of the viscously damped system and exponential stability after replacing memory with instantaneous damping. Under these conditions, the squared semigroup norm is bounded above and below by constant multiples of $\rho_w(t)+k(1+t)$, with constants independent of the weight. Here $\rho_w$ is the exact squared norm of autonomous multiplication. If either condition fails, the norm restricted to purely mechanical data is identically one. When both hold, the squared norm on purely mechanical data is asymptotic to $\gamma\norm{BA^{-1/2}}^2k(2t)$. An operator-norm asymptotic decomposition separates inherited memory from the leading contribution generated by the initial displacement. The same equivalent holds whenever $\rho_w(t)=o(k(1+t))$. At the critical threshold, scalar integral equations give exact constants, for the polynomial weight when the slowly varying factor converges and for an intrinsic weight without this condition. The proof combines a spectral correction of the mechanical dynamics with operator-valued Wiener inversion in polynomially weighted convolution algebras. The framework allows noncompact resolvents, noncommuting operators and atomic diffusive measures. Applications include fractional memory and damped wave equations under geometric control, as well as a wave equation in which memory compensates for degenerate viscous damping. In the tempered case, a scalar counterexample rules out universal transfer of the autonomous profile.
\end{abstract}


\section{Introduction}\label{sec:intro}
Memory effects with arbitrarily long relaxation times arise in viscoelasticity, acoustics and fractional dissipation. For such systems, strong stability often holds, but uniform decay on the energy unit ball fails. A natural remedy is to restrict the initial data. This raises a structural question. Which part of the decay can be obtained by weighting the initial memory, and which part is intrinsic to the coupled dynamics?

Weighting the initial memory transfers the optimal decay order of the autonomous memory evolution, up to a saturation profile generated by the mechanics itself. This transfer holds if and only if two conditions on the mechanics without memory are satisfied. The saturation profile does not depend on the weight, and its leading constant for purely mechanical data is explicit. In the energy space, the decay can thus be split into an inherited part, which weights can improve, and a generated part, which no weight on the initial memory can remove.

To formulate this question, let $H$ and $Y$ be Hilbert spaces and consider abstract second-order systems of the form
\[
 \frac{\partial^2u}{\partial t^2}+Au+D\frac{\partial u}{\partial t}+\gamma B^*\int_0^t k(t-s)B\frac{\partial u}{\partial t}(s)\,ds=0,
\]
where $A$ is strictly positive and self-adjoint, $D$ is bounded, self-adjoint and nonnegative, and $B$ is bounded from $H$ to $Y$. The kernel $k$ is completely monotone. This equation corresponds to zero initial memory. The diffusive realization in Section~\ref{sec:framework} allows arbitrary initial internal states in the energy space. We investigate the non-tempered regime, in which the diffusive measure has relaxation frequencies arbitrarily close to zero and its distribution function is regularly varying at zero with index $\alpha>0$.

This question is related to two lines of research. The first concerns fractional and diffusive dissipation. Diffusive realizations of memory operators rest on the representation of completely monotone functions by positive measures \cite{ssv}. Diffusive representations of pseudo-differential time operators, including fractional ones, go back to Montseny \cite{montseny}. Matignon \cite{matignon} studies stability properties of fractional differential systems. Matignon and Prieur \cite{matignonprieur} study asymptotic stability of finite-dimensional conservative systems coupled to diffusive dynamics. They extend this analysis to the Webster--Lokshin equation \cite{mp2014}. Monteghetti, Haine and Matignon \cite{mhm} prove asymptotic stability of the multidimensional wave equation coupled with positive-real impedance boundary conditions, through dissipative realizations of the impedance operator. The works of Mbodje \cite{mbodje}, Achouri, Amroun and Benaissa \cite{aab}, and Akil and Wehbe \cite{akil} illustrate stabilization difficulties for waves and beams with fractional boundary dissipation. In an abstract setting, Ammari, Hassine and Robbiano \cite{ahr,ahrbook} use an auxiliary dissipative system to transfer resolvent estimates. They identify the spectral obstruction at zero in the non-tempered case \cite[Proposition~6.1]{ahr}. Assuming that the imaginary axis lies in the resolvent set of the generator, their Theorem~6.1 transfers an auxiliary resolvent growth $M(|\omega|)$ to a bound of order $|\omega|^{1-\alpha}M(|\omega|)$ under positive tempering, where $0<\alpha<1$ is the fractional order. We investigate two-sided time-domain transfer between weighted diffusive spaces and the energy space.

The second line of research is linear viscoelasticity. There, the relations between kernel decay, initial data and energy decay have been extensively investigated \cite{mustafa,guesmia,danese,cp2020,cdp}. Conti, Dell'Oro and Pata \cite{cdp2022} analyse the connections between the decay of the viscoelastic semigroup, the decay of the memory kernel and the spectrum of the generator. Here the decay on weighted spaces is split quantitatively into an inherited and a generated contribution. Fabrizio, Giorgi and Pata \cite{fgp} develop a formulation of equations with memory based on a notion of state rather than on the past history. For weakly dissipative second-order systems with memory, Muñoz Rivera and Naso \cite[Theorem~3.1]{mrn2010} prove polynomial decay with logarithmic factors for data in the domain of the generator. They show that the polynomial exponent cannot be improved on this domain. Here optimality is stated in operator norm between weighted spaces. For an Euler--Bernoulli beam with boundary memory, Anassé, Bomisso and Kpata \cite{abk} investigate optimal energy decay and spectrum-determined exponential stability. The present work addresses a complementary question in an abstract setting with bounded memory observation: the characterization of uniform decay between weighted memory spaces and the energy space, together with its intrinsic saturation mechanism. Jin, Liang and Xiao \cite{jlx2023} establish optimal stability results for coupled second-order evolution equations with indirect memory damping under weak conditions on the kernel, with Timoshenko systems as examples. In a recent preprint \cite{jlx2026}, they remove the equal-wave-speeds-type hypothesis and allow integrable memory kernels that are oscillating or sign-varying. They obtain an optimal polynomial stability result for the energy. Their kernels are integrable and satisfy a generalized positive definiteness condition. Here the kernels are completely monotone and possibly nonintegrable. The interplay of frictional and hereditary dissipation has been studied, in particular, by Cavalcanti and coauthors \cite{cav2014,cav2015}. In \cite{cav2015}, the decay rate is given in terms of the growth of the kernel and the regularity of the initial data. Here transfer is characterized by necessary and sufficient conditions. Oliveira, Portillo Oquendo and Buriol \cite{opb} determine optimal polynomial rates for strong solutions of weakly coupled systems with indirect damping by fractional memory under an exponential decay assumption on the memory kernel. For scalar Volterra equations, Appleby \cite{appleby2010} obtains pointwise asymptotics depending on the regular variation of the kernel and of the initial history. These results motivate a distinction between optimal trajectory decay, uniform decay on classes of regular data, and equivalence of operator norms between weighted memory spaces. Here we address the latter question for velocity-dependent memory with possibly nonintegrable kernels, through its diffusive realization.

Our method extends our earlier work \cite{articleA}, where we introduced the \emph{weighted right-translation norm approach} for centered history spaces. Its principle is to compare the coupled semigroup with weighted autonomous translation. Its diffusive counterpart, introduced here as the \emph{weighted multiplication-semigroup norm approach}, acts directly on the initial diffusive state $q_0$. With zero initial memory, the initial displacement still generates memory. The proof combines a spectral correction of the mechanics with operator-valued Wiener inversion in polynomially weighted convolution algebras \cite{bp,bk,gls,prussvolterra}.

This approach leads to Theorem~\ref{thm:main}, which characterizes transfer by two mechanical conditions. The first, denoted (HF) for high frequency, requires uniform high-frequency resolvent control of the viscously damped mechanics. The second, denoted (CO) for complementary observation, requires exponential stability of the complementary dynamics obtained by adding $B^*B$ to instantaneous damping. Frequency-domain observability conditions of this kind, including Hautus-type tests, belong to the general theory of damped semigroups \cite{chill2023}. Thus spatially bounded memory observation can complement degenerate viscous dissipation but cannot compensate for a lack of uniform high-frequency control. The result covers continuous spectra, noncommuting damping and arbitrary coupling strength.

Under these conditions, for every admissible measurable weight $w$, we establish
\begin{equation*}
 c[\rho_w(t)+k(1+t)]\leq\norm{T(t)}_{\Lop(\X_w,\X)}^2\leq C[\rho_w(t)+k(1+t)],\qquad\text{for all }t\geq0,
\end{equation*}
with constants independent of $w$ for a fixed system. Here $\rho_w$ is defined by
\[
 \rho_w(t)=\esssup_{\xi>0}\frac{e^{-2\xi t}}{w(\xi)},
\]
with essential supremum relative to the diffusive measure. The profile $\rho_w$ represents inherited memory, whereas $k(1+t)$ describes saturation caused by generated memory. If either mechanical condition fails, we instead prove that $\norm{T(t)\iota}=1$ for every $t\geq0$, where $\iota$ embeds data with zero initial memory. No weighting of the initial memory alone can then restore uniform decay.

Under (HF) and (CO), direct transfer holds if and only if $k(1+t)=O(\rho_w(t))$. A direct comparison of the evolutions then identifies three asymptotic constants. First, when $k(1+t)=o(\rho_w(t))$, the ratio $\norm{T(t)}_{\Lop(\X_w,\X)}^2/\rho_w(t)$ tends to one. Second, for purely mechanical data, we obtain the exact equivalent
\[
 \norm{T(t)\iota}^2\sim \gamma\norm{BA^{-1/2}}_{\Lop(H,Y)}^2 k(2t).
\]
This formula identifies the contribution of stiffness and observation to saturation. Third, the same equivalent holds for $\norm{T(t)}_{\Lop(\X_w,\X)}^2$ whenever $\rho_w(t)=o(k(1+t))$, in particular on $\X_{w_\theta}$ for $2\theta>\alpha$. It follows from an operator-norm asymptotic decomposition, which separates the inherited and generated contributions for every weight that diverges essentially at zero. At the critical polynomial weight $2\theta=\alpha$, Proposition~\ref{prop:criticalconstant} identifies the exact asymptotic constant by a scalar integral equation when $L(t)\to\ell\in(0,\infty)$. A scalar example with an oscillating slowly varying factor shows that the normalized norm need not converge in general. For $w_\theta(\xi)=(1+\xi^{-1})^{2\theta}$ and $0<2\theta<\alpha$, we obtain in particular $t^{2\theta}\norm{T(t)}_{\Lop(\X_{w_\theta},\X)}^2\to(\theta/e)^{2\theta}$. We also construct an intrinsic critical weight for which normalization by the memory kernel yields an asymptotic constant depending only on $\alpha$ and the saturation constant $\kappa$, without any convergence assumption on the slowly varying factor (Corollary~\ref{cor:intrinsic}). Atomic diffusive measures are included. Regular variation is used through the uniform convergence theorems, Potter bounds and Karamata's theorem \cite[Theorems~1.2.1, 1.5.2, 1.5.6 and~1.5.11]{bgt}.

The paper is organized as follows. Section~\ref{sec:framework} establishes the diffusive setting. Section~\ref{sec:transfer} proves the main theorem and derives directly verifiable frequency-domain criteria. Section~\ref{sec:applications} gives applications to kernels and to partial differential equations (PDEs), including systems whose mechanics alone is not exponentially stable. It also gives a counterexample to universal transfer for tempered memory. Section~\ref{sec:conclusion} concludes.

\section{Abstract setting and diffusive realization}\label{sec:framework}
\subsection{Functional setting and assumptions}
Let $H,Y$ be complex Hilbert spaces with inner products linear in the first variable. Let $A:D(A)\subset H\to H$ be self-adjoint with $A\geq a_0I$, $a_0>0$. Set $V=D(A^{1/2})$ with norm $\norm{A^{1/2}u}_H$ and $\Hc=V\times H$ with its product energy norm. Let $D\in\Lop(H)$ be self-adjoint and nonnegative, $B\in\Lop(H,Y)$ nonzero, and $\gamma>0$. The superscript $*$ denotes the Hilbert space adjoint. We consider the system
\begin{equation}\label{sys}
\begin{cases}
 \dfrac{\partial^2u}{\partial t^2}+Au+D\dfrac{\partial u}{\partial t}+\gamma B^*Jq=0,\\[2mm]
 \dfrac{\partial q}{\partial t}(t,\xi)+\xi q(t,\xi)=B\dfrac{\partial u}{\partial t}(t),\\[2mm]
 u(0)=u_0,\quad \dfrac{\partial u}{\partial t}(0)=v_0,\quad q(0)=q_0.
\end{cases}
\end{equation}
We write $x_0=(u_0,v_0)$ and $U_0=(u_0,v_0,q_0)$. Let $\nu$ be a positive Borel measure on $(0,\infty)$. The observation of the diffusive state is defined by
\begin{equation*}
 Jq=\int_{(0,\infty)}q(\xi)\,\nu(d\xi).
\end{equation*}
The completely monotone kernel is defined by
\begin{equation*}
 k(t)=\int_{(0,\infty)}e^{-\xi t}\nu(d\xi),\qquad\text{for all }t>0.
\end{equation*}
By Bernstein's theorem \cite[Theorem~1.4]{ssv}, completely monotone kernels vanishing at infinity are exactly the Laplace transforms of positive Borel measures on $(0,\infty)$. We separate the generation assumption (H1) from the asymptotic assumption (H2) determining saturation.
\begin{enumerate}[label=\textbf{(H\arabic*)},leftmargin=*]
\item The measure $\nu$ satisfies $\int(1+\xi)^{-1}\nu(d\xi)<\infty$ and has no atom at zero.
\item Its distribution function $N_\nu(r)=\nu((0,r])$ satisfies
\begin{equation*}
 N_\nu(r)\sim\frac{c_\nu}{\alpha}r^\alpha L(1/r)\qquad\text{as } r\downarrow0,\qquad\text{with } c_\nu>0\text{ and }\alpha>0,
\end{equation*}
where $L$ is positive, measurable and slowly varying at infinity, that is, $L(at)/L(t)\to1$ for every $a>0$.
\end{enumerate}
In particular (H2) holds for a measure with density $h_\nu(r)\sim c_\nu r^{\alpha-1}L(1/r)$ near zero by Karamata's theorem. Atoms in $(0,\infty)$ are allowed. Unless specified otherwise, positive constants $c,C$ may vary from line to line and depend on the fixed system and measure but not on time, initial data or the weight.

\begin{lemma}\label{lem:k}
Under (H1)--(H2), $k$ is locally integrable on $[0,\infty)$ and
\begin{align}
 k(t)&\sim c_\nu\Gamma(\alpha)t^{-\alpha}L(t),&t\to\infty,\label{kasym}\\
 |k'(t)|&\leq C k(t)/t,&t\geq1.\nonumber
\end{align}
For $0\leq r<\alpha$, $\int_1^\infty t^r|k'(t)|dt<\infty$. In particular $k(t)\to0$ and $\inf\operatorname{supp}\nu=0$. The Stieltjes transform of $\nu$ is defined by $\widehat k(z)=\int(z+\xi)^{-1}d\nu$ for $\Reop z\geq0$, $z\neq0$, and is finite there by (H1). The following statements hold.
\begin{enumerate}[label=\textup{(\alph*)},leftmargin=*]
\item If $0<\alpha<1$, $k\notin L^1(0,\infty)$ and
\begin{equation*}
 \widehat k(z)\sim\frac{c_\nu\pi}{\sin(\pi\alpha)}z^{\alpha-1}L(1/z)\qquad\text{as } z\downarrow0.
\end{equation*}
\item If $\alpha=1$, $k\in L^1$ if and only if $\int_{t_*}^\infty L(t)dt/t<\infty$ for $t_*$ sufficiently large. In the nonintegrable case,
\[\widehat k(z)\sim c_\nu\int_{t_*}^{1/z} L(t)\,dt/t.\]
\item If $\alpha>1$, $k\in L^1$. In every integrable case $\widehat k(z)\to\int_0^\infty k(t)dt=\int\xi^{-1}d\nu<\infty$.
\end{enumerate}
\end{lemma}
\begin{proof}
Tonelli's theorem gives $\int_0^1 k(t)dt=\int(1-e^{-\xi})\xi^{-1}d\nu<\infty$, and
\[
 k(t)=t\int_0^\infty e^{-tr}N_\nu(r)dr\qquad\text{and}\qquad \widehat k(z)=\int_0^\infty\frac{N_\nu(r)}{(z+r)^2}dr.
\]
For the first equivalence use $s=tr$ and the Potter bounds \cite{bgt} with an exponent $\delta\in(0,\alpha)$ on $r<r_0$. The limiting integral is $\Gamma(1+\alpha)$. The remaining part is exponentially small. Indeed, for $t\geq1$ and $r\geq r_0$, we have $e^{-tr}=e^{-(t-1)r}e^{-r}\leq e^{-(t-1)r_0}e^{-r}$, and the representation of $k$ at $t=1$ gives
\[
 t\int_{r_0}^\infty e^{-tr}N_\nu(r)\,dr\leq t\,e^{-(t-1)r_0}\int_0^\infty e^{-r}N_\nu(r)\,dr=t\,e^{-(t-1)r_0}\,k(1).
\]
For $\alpha<1$, use $s=r/z$ in the second integral with $0<\delta<\min(\alpha,1-\alpha)$. The limiting integral is $\int_0^\infty s^\alpha(1+s)^{-2}ds=\alpha\pi/\sin(\pi\alpha)$. The contribution of $r\geq r_0$ is bounded by (H1) and negligible. Complete monotonicity gives $-k'(t)\leq Ct^{-1}k(t/2)\leq Ct^{-1}k(t)$ for $t\geq1$. The moment estimate holds for every $\alpha>0$ by Potter bounds. The integrability statements for $\alpha\ne1$ follow from the same bounds.

When $\alpha=1$, comparison with $c_\nu L(t)/t$ gives the integrability criterion. In the divergent case put $I(R)=\int_{t_*}^R L(t)dt/t$. Uniform convergence of slow variation on $[e^{-m},1]$ gives $\liminf I(R)/L(R)\geq m$ for every positive integer $m$. Hence $L(R)=o(I(R))$. For $R=1/z$, $\int_0^R k(t)dt\sim c_\nu I(R)$. The error from multiplication by $e^{-t/R}$ on $[0,R]$ is bounded by $R^{-1}\int_0^R tk(t)dt=O(L(R))$ by Karamata. The remaining tail $\int_R^\infty e^{-t/R}k(t)dt$ is $O(L(R))$ by Potter bounds. This proves (b). In the integrable case monotone convergence and Tonelli give the asserted limit. Finally (H2) implies positive mass arbitrarily near zero.
\end{proof}
The transfer estimates apply to both integrable and nonintegrable kernels.

\subsection{Diffusive semigroup and weighted spaces}
We now realize \eqref{sys} as an evolution equation in an energy space. Let $L^1_\nu(Y)$ denote the space of $Y$-valued functions on $(0,\infty)$ that are Bochner integrable with respect to $\nu$. Let $\M=L^2((0,\infty),\nu;Y)$ and $\X=V\times H\times\M$ with norm
\begin{equation*}
 \norm{(u,v,q)}_\X^2=\norm{A^{1/2}u}_H^2+\norm v_H^2+\gamma\norm q_\M^2.
\end{equation*}
The generator is defined by
\begin{equation*}
 \G(u,v,q)=(v,-Au-Dv-\gamma B^*Jq,-\xi q+Bv)
\end{equation*}
on the domain consisting of all $U=(u,v,q)\in\X$ such that $u\in D(A)$, $v\in V$, $q\in L^1_\nu(Y)$ and $-\xi q+Bv\in\M$.
\begin{proposition}\label{prop:gen}
Under (H1), $\G$ is maximally dissipative and generates a contraction semigroup $T(t)$ on $\X$. For strong solutions,
\begin{equation}\label{diss}
 \frac{d}{dt}\frac{\norm{T(t)U_0}_\X^2}{2}=-\Reop(Dv,v)_H-\gamma\int\xi\norm{q(\xi)}_Y^2d\nu.
\end{equation}
\end{proposition}
\begin{proof}
For $U\in D(\G)$, $\xi^{1/2}q\in\M$: on $\xi\leq1$ use $q\in\M$, and on $\xi>1$ write $q=(Bv-h)/\xi$ with $h=-\xi q+Bv\in\M$ and apply (H1). Cancellation gives
\[\Reop(\G U,U)_\X=-\Reop(Dv,v)_H-\gamma\int\xi\norm q_Y^2d\nu\leq0.\]
For $s>0$ and $F=(f,g,h)\in\X$, solve $(sI-\G)U=F$ by setting
\[v=su-f\qquad\text{and}\qquad q(\xi)=\frac{sBu-Bf+h(\xi)}{s+\xi}.\]
Both $\widehat k(s)$ and $\int(s+\xi)^{-2}d\nu$ are finite, so $\mathcal K_sh=\int(s+\xi)^{-1}h(\xi)d\nu$ exists in $Y$. The remaining equation is
\[
 (A+sD+s^2I+\gamma s\widehat k(s)B^*B)u
 =g+sf+Df+\gamma\widehat k(s)B^*Bf-\gamma B^*\mathcal K_sh.
\]
The associated form on $V$ is bounded and coercive. Lax--Milgram gives $u\in V$, and the equation implies $Au\in H$. Reconstruction yields $v\in V$, $q\in\M\cap L^1_\nu(Y)$ and $-\xi q+Bv=sq-h\in\M$. Thus $\Imop(sI-\G)=\X$. To see density, if $F\perp D(\G)$, write $F=(sI-\G)U$ and take the real part of the inner product with $U$. Dissipativity forces $U=0$, then $F=0$. Lumer--Phillips proves generation, and the preceding identity gives \eqref{diss}.
\end{proof}
\begin{remark}[Role of (H1)]\label{rem:H1}
Hypothesis (H2) does not imply (H1). Let $\nu$ be the Lebesgue measure on $(0,\infty)$. Then $N_\nu(r)=r$, so that (H2) holds with $\alpha=1$, $c_\nu=1$ and $L\equiv1$. However,
\[
 \int_{(0,\infty)}\frac{d\xi}{1+\xi}=+\infty,
\]
and (H1) fails. In this case the domain of $\G$ is not dense in $\X$. Indeed, let $U=(u,v,q)\in D(\G)$ and $h=-\xi q+Bv\in\M$. On $(1,\infty)$ we have $q=(Bv-h)/\xi$, and the Cauchy--Schwarz inequality gives
\[
 \int_1^\infty\frac{\norm{h(\xi)}_Y}{\xi}\,d\xi\leq\norm h_\M\Bigl(\int_1^\infty\frac{d\xi}{\xi^2}\Bigr)^{1/2}<\infty.
\]
Since $q\in L^1_\nu(Y)$ and $\int_1^\infty\xi^{-1}d\xi=+\infty$, this forces $Bv=0$. Hence $D(\G)$ is contained in the closed subspace $\{(u,v,q)\in\X: Bv=0\}$. This subspace is proper because $B\neq0$, so $\G$ cannot generate a $C_0$-semigroup on $\X$.
\end{remark}
Under (H1), for arbitrary initial data, the memory component satisfies
\begin{equation}\label{qrep}
 q(t,\xi)=e^{-\xi t}q_0(\xi)+\int_0^t e^{-\xi(t-s)}Bv(s)ds.
\end{equation}
This identity holds first for strong solutions. For an arbitrary datum, fix $0<r_1<r_2<\infty$. The measure $\nu$ is finite on $(r_1,r_2)$ by (H1), and both sides of \eqref{qrep}, restricted to $(r_1,r_2)$, depend continuously on $U_0\in\X$ in $L^2((r_1,r_2),\nu;Y)$. Density of $D(\G)$ gives \eqref{qrep} on $(r_1,r_2)$. Letting $r_1\downarrow0$ and $r_2\uparrow\infty$ yields \eqref{qrep} $\nu$-almost everywhere. On bounded time intervals, the integral term is controlled in $\M$ by $\int\min(t,\xi^{-1})^2d\nu<\infty$. If $q_0=0$, the term $Jq$ is the convolution $k*Bu_t$.

An admissible weight is a measurable $w:(0,\infty)\to[1,\infty)$, finite $\nu$-almost everywhere. Define
\begin{equation*}
 \X_w=V\times H\times L^2(w\,d\nu;Y),\qquad\text{with}\qquad
 \norm U_{\X_w}^2=\norm{A^{1/2}u}^2+\norm v^2+\gamma\int w\norm q^2d\nu.
\end{equation*}
We study $T(t)$ as an operator from $\X_w$ to $\X$.
\begin{proposition}\label{prop:aut}
For the multiplication semigroup $S_\nu(t)q=e^{-\xi t}q$,
\begin{equation}\label{rho}
 \rho_w(t):=\norm{S_\nu(t)}_{\Lop(L^2(w\,d\nu;Y),\M)}^2=\esssup_{\xi>0}\frac{e^{-2\xi t}}{w(\xi)},
\end{equation}
where the essential supremum is relative to $\nu$.
\end{proposition}
\begin{proof}
Integrating the pointwise bound gives the upper estimate. For the lower one choose a nonzero function supported on a positive-measure set where the quotient is arbitrarily close to its essential supremum. By truncation the set can be chosen with finite measure and bounded $w$, using sigma-finiteness and almost-everywhere finiteness of $w$.
\end{proof}
\begin{remark}[Zero-frequency obstruction]\label{rem:zero}
Under (H2), zero belongs to the approximate point spectrum of $\G$. For $y\in Y$ of norm one, set $q_\delta=y\mathbf1_{(0,\delta]}/\sqrt{\gamma N_\nu(\delta)}$. Then $U_\delta=(0,0,q_\delta)\in D(\G)$ has norm one, while $\norm{Jq_\delta}=\sqrt{N_\nu(\delta)/\gamma}\to0$ and $\sqrt\gamma\norm{\xi q_\delta}_\M\leq\delta$. Thus $\G U_\delta\to0$. This argument also applies to atomic measures.
\end{remark}
Remark~\ref{rem:zero} shows that $T(t)$ cannot decay uniformly on $\X$. This is why we study $T(t)$ from the weighted spaces $\X_w$ into $\X$.

\section{Two-sided transfer: characterization and saturation}\label{sec:transfer}
\subsection{Statement of the main theorem}
Define $\Am(u,v)=(v,-Au-Dv)$ and $\mathcal A_c(u,v)=(v,-Au-(D+B^*B)v)$ with common domain $D(A)\times V$. Both generate contraction semigroups on $\Hc$. Consider the conditions
\begin{align}
&\exists R,C>0:\quad \norm x_\Hc\leq C\norm{(i\omega I-\Am)x}_\Hc,\quad\text{for all }x\in D(\Am)\text{ and }|\omega|\geq R,\tag{HF}\\
&\exists M,\eta>0:\quad \norm{e^{t\mathcal A_c}}_{\Lop(\Hc)}\leq Me^{-\eta t},\quad\text{for all }t\geq0.\tag{CO}
\end{align}
Since $\Am$ generates a contraction semigroup, (HF) is equivalent to $i\omega\in\rho(\Am)$ with $\norm{(i\omega I-\Am)^{-1}}_{\Lop(\Hc)}\leq C$ for $|\omega|\geq R$, by the argument in the proof of Lemma~\ref{lem:gp}.
Let $\iota:\Hc\to\X$, $\iota x=(x,0)$, be the isometric embedding, which is also isometric into every $\X_w$.
\begin{theorem}[Two-sided transfer and saturation]\label{thm:main}
Under (H1)--(H2), the following statements are equivalent.
\begin{enumerate}[label=\textup{(\roman*)},leftmargin=*]
\item Conditions (HF) and (CO) hold.
\item There are $c,C>0$, independent of $w$, such that for every admissible weight and every $t\geq0$,
\begin{equation}\label{main}
 \begin{aligned}c[\rho_w(t)+k(1+t)]&\leq\norm{T(t)}_{\Lop(\X_w,\X)}^2\\&\leq C[\rho_w(t)+k(1+t)].\end{aligned}
\end{equation}
\item For some $\theta>0$, with $w_\theta(\xi)=(1+\xi^{-1})^{2\theta}$, $\norm{T(t)}_{\Lop(\X_{w_\theta},\X)}\to0$.
\item $\norm{T(t)\iota}_{\Lop(\Hc,\X)}\to0$.
\end{enumerate}
If these conditions hold, then
\begin{equation}\label{pureexact}
 \lim_{t\to\infty}\frac{\norm{T(t)\iota}_{\Lop(\Hc,\X)}^2}{k(2t)}=\gamma\norm{BA^{-1/2}}_{\Lop(H,Y)}^2.
\end{equation}
In particular,
\begin{equation}\label{pure}
 ck(1+t)\leq\norm{T(t)\iota}^2\leq Ck(1+t),\qquad\text{for all }t\geq0.
\end{equation}
Otherwise, for every admissible weight and every $t\geq0$,
\begin{equation}\label{fail}
 \norm{T(t)\iota}_{\Lop(\Hc,\X)}=\norm{T(t)}_{\Lop(\X_w,\X)}=1.
\end{equation}
\end{theorem}
\begin{corollary}[Direct transfer criterion]\label{cor:direct}
Assume (HF) and (CO), and fix an admissible weight $w$. There exists $C_w>0$ such that $c\rho_w(t)\leq\norm{T(t)}_{\Lop(\X_w,\X)}^2\leq C_w\rho_w(t)$ for all $t\geq0$ if and only if $k(1+t)\leq C_0\rho_w(t)$ for all $t\geq0$ and some $C_0>0$. The lower constant $c$ is independent of $w$, whereas $C_w$ and $C_0$ may depend on $w$. If $\rho_w(t)\to0$ and either mechanical condition fails, direct transfer is impossible.
\end{corollary}
\begin{remark}
If a mechanical condition fails, two-sided comparison with $\rho_w$ remains possible precisely when $\inf_{t\geq0}\rho_w(t)>0$. It then describes no decay, as for $w=1$.
\end{remark}

\subsection{Proof of the main theorem}
The proof has two parts. Necessity is obtained from mechanical approximate eigenvectors. Sufficiency follows in four steps. We first build an exponentially stable reference system. We then prove uniform decay of the mechanical component. Next we estimate the generated memory and compare the coupled and autonomous evolutions. Finally we identify the saturation constant.
\subsubsection{Necessity: mechanical approximate eigenvectors}
We first recall a consequence of the Gearhart--Prüss theorem.
\begin{lemma}\label{lem:gp}
For a contraction semigroup generator $\mathcal G$ on a Hilbert space, failure of exponential stability implies the existence of $\omega_n\in\R$ and $x_n\in D(\mathcal G)$ with $\norm{x_n}=1$ and $(i\omega_n I-\mathcal G)x_n\to0$.
\end{lemma}
\begin{proof}
Otherwise $\norm{(i\omega I-\mathcal G)x}\geq c\norm x$ uniformly. For $0<a<c/2$, $a+i\omega\in\rho(\mathcal G)$ and $\norm{(a+i\omega-\mathcal G)^{-1}}\leq(c-a)^{-1}$. A Neumann series for $I-a(a+i\omega-\mathcal G)^{-1}$ gives $i\R\subset\rho(\mathcal G)$ with uniform bound $1/(c-2a)$. Gearhart--Prüss \cite[Theorem~4.5]{gearhart}, \cite{pruss} yields exponential stability.
\end{proof}
\begin{lemma}\label{lem:obstruction}
If (HF) or (CO) fails, \eqref{fail} holds.
\end{lemma}
\begin{proof}
If (HF) fails, choose normalized $x_n=(u_n,v_n)\in D(\Am)$ with $|\omega_n|\to\infty$ and $(i\omega_n I-\Am)x_n\to0$. Put
\[q_n(\xi)=\frac{Bv_n}{i\omega_n+\xi}\qquad\text{and}\qquad U_n=(x_n,q_n).\]
By (H1), $U_n\in D(\G)$. Dominated convergence using $(1+\xi)^{-1}$ gives $\int(\xi^2+\omega_n^2)^{-1}d\nu\to0$ and $\widehat k(i\omega_n)\to0$. Boundedness of $B$ yields $q_n\to0$ in $\M$ and $Jq_n=\widehat k(i\omega_n)Bv_n\to0$. Consequently
\begin{equation}\label{quasimode}
 \norm{U_n}_\X\to1\qquad\text{and}\qquad(i\omega_n I-\G)U_n\to0.
\end{equation}
If (CO) fails, Lemma~\ref{lem:gp} supplies normalized approximate eigenvectors $x_n$ of $\mathcal A_c$. Since $A\geq a_0I$, $0\in\rho(\mathcal A_c)$ by direct solution, so the frequencies can be assumed bounded away from zero. Dissipativity gives
\[\norm{D^{1/2}v_n}^2+\norm{Bv_n}^2=\Reop((i\omega_n I-\mathcal A_c)x_n,x_n)_\Hc\to0.\]
It follows that $(i\omega_n I-\Am)x_n\to0$. For $q_n$ as above, the frequency lower bound ensures uniform bounds on $\widehat k(i\omega_n)$ and $\int(\xi^2+\omega_n^2)^{-1}d\nu$. Since $Bv_n\to0$, again $q_n,Jq_n\to0$ and \eqref{quasimode} holds.

In both cases variation of constants gives, for each fixed $t\geq0$,
\[\norm{T(t)U_n-e^{i\omega_nt}U_n}_\X\leq t\norm{(i\omega_n I-\G)U_n}_\X\to0.\]
Contractivity implies $\norm{T(t)\iota x_n-T(t)U_n}\to0$, hence $\norm{T(t)\iota x_n}\to1$. Each $\iota x_n$ has norm one in every $\X_w$, and $\X_w$ embeds contractively in $\X$. This proves \eqref{fail}.
\end{proof}

\subsubsection{Sufficiency: a reference mechanical system}
For the sufficiency, we replace the possibly degenerate damping $D$ by a damping that is effective on a bounded spectral band of $A$.
\begin{lemma}\label{lem:reference}
Under (HF), choose $M_0>\max(a_0,R^2)$, $P=\mathbf1_{[a_0,M_0]}(A)$ and $\varepsilon>0$. The operator $\mathcal A_P(u,v)=(v,-Au-(D+\varepsilon P)v)$ generates a semigroup $R_P(t)$ satisfying $\norm{R_P(t)}_{\Lop(\Hc)}\leq M_Pe^{-\eta_Pt}$ for some $M_P,\eta_P>0$ and all $t\geq0$.
\end{lemma}
\begin{proof}
Otherwise Lemma~\ref{lem:gp} gives normalized approximate eigenvectors $x_n=(u_n,v_n)$ of $\mathcal A_P$. Dissipativity yields $D^{1/2}v_n\to0$, $Pv_n\to0$. Hence $(i\omega_n I-\Am)x_n\to0$ and (HF) implies $|\omega_n|<R$ eventually. Since $0\in\rho(\mathcal A_P)$, the frequencies are bounded away from zero. Write $f_n=i\omega_nu_n-v_n\to0$ in $V$ and $g_n=i\omega_nv_n+Au_n+(D+\varepsilon P)v_n\to0$ in $H$. Then $Pu_n\to0$ and
\[(A-\omega_n^2I)u_n=g_n+i\omega_nf_n-(D+\varepsilon P)v_n\to0.\]
On $(I-P)H$, $A-\omega_n^2I\geq(M_0-R^2)I$, so $(I-P)u_n\to0$. Thus $u_n,Au_n\to0$ in $H$, and $\norm{A^{1/2}u_n}^2\leq\norm{Au_n}\norm{u_n}\to0$. Also $v_n\to0$, contradicting normalization.
\end{proof}
The projector $P$ may have infinite rank.

\subsubsection{Uniform decay of the mechanical component}
The reference system allows us to write the mechanical component as the solution of a convolution equation with integrable kernel.
Let $\mathfrak B$ be a unital Banach algebra. For $r\geq0$, let $\mathcal W_r$ be the space of strongly measurable $K:\R\to\mathfrak B$ with
\[
 \norm K_r=\int_\R(1+|s|)^r\norm{K(s)}_{\mathfrak B}\,ds<\infty.
\]
Since $(1+|s+\sigma|)^r\leq(1+|s|)^r(1+|\sigma|)^r$, the space $\mathcal W_r$ is a Banach algebra for convolution, denoted by $\star$. We write the elements of its unitization as $I+K$.
\begin{lemma}[Weighted inversion]\label{lem:weighted}
Let $r\geq0$ and $K\in\mathcal W_r$. Assume that $I+K$ is invertible in the unitization of $\mathcal W_0$, with inverse $I+L$. Then $L\in\mathcal W_r$.
\end{lemma}
\begin{proof}
For $R>0$, set $L_R=\mathbf 1_{[-R,R]}L$. Then $L_R\in\mathcal W_r$, and we fix $R$ such that $(1+\norm K_0)\norm{L-L_R}_0<1$. Define $E=-K-L_R-K\star L_R\in\mathcal W_r$. Then
\[
 (I+K)\star(I+L_R)=I-E\qquad\text{and}\qquad E=(I+K)\star(L-L_R),
\]
so that $\norm E_0<1$. For $n\geq1$ and $s_1,\dots,s_n\in\R$, we have
\[
 (1+|s_1+\cdots+s_n|)^r\leq n^{\max(r-1,0)}\sum_{j=1}^n(1+|s_j|)^r.
\]
Tonelli's theorem and the submultiplicativity of the norm of $\mathfrak B$ then give
\[
 \norm{E^{\star n}}_r\leq n^{\max(r,1)}\norm E_r\norm E_0^{n-1}.
\]
Hence the series $S=\sum_{n\geq1}E^{\star n}$ converges in $\mathcal W_r$, and $(I-E)\star(I+S)=I$. It follows that $(I+L_R)\star(I+S)$ is a right inverse of $I+K$ in the unitization of $\mathcal W_0$. By uniqueness of the inverse, it equals $I+L$. Therefore $L=L_R+S+L_R\star S\in\mathcal W_r$.
\end{proof}
\begin{lemma}\label{lem:mechanical}
Under (HF) and (CO), for all $U_0\in\X$ and $t\geq0$,
\begin{equation}\label{mech}
 \norm{x(t)}_\Hc\leq Cp(t)\norm{U_0}_\X,\qquad\text{where}\quad x(t)=(u(t),v(t))\quad\text{and}\quad p(t)=\sqrt{k(1+t)}.
\end{equation}
If $q_0=0$, then for every $\alpha/2<r<\alpha$,
\begin{equation}\label{mechimp}
 \norm{x(t)}_\Hc\leq C_r(1+t)^{-r}\norm{x_0}_\Hc.
\end{equation}
\end{lemma}
\begin{proof}
\textit{Step 1. Reduction to an integrable convolution.}
Introduce $\mathcal L y=(0,B^*y)$, $C_v(u,v)=Bv$, $C_u(u,v)=Bu$, $\mathcal P(u,v)=(0,Pv)$ and $\mathcal E(t)=R_P(t)\mathcal L$. By Cauchy--Schwarz,
\begin{equation}\label{f0}
 f_0(t)=\int e^{-\xi t}q_0(\xi)d\nu\qquad\text{satisfies}\qquad\norm{f_0(t)}\leq\sqrt{k(2t)}\norm{q_0}_\M.
\end{equation}
It is locally integrable by (H1). Choose a smooth cutoff $\chi$, equal to one on $[0,1]$ and zero on $[2,\infty)$, with $0\leq\chi\leq1$. Set $k_s=\chi k$ and $k_\ell=(1-\chi)k$. Then $k_s\in L^1$, $k_\ell(0)=0$, and integration by parts gives
\begin{equation*}
 k_\ell*Bv=k_\ell'*Bu-k_\ell(t)Bu_0.
\end{equation*}
Variation of constants for $R_P$ yields
\begin{equation}\label{volterra}
 x+K*x=F,
\end{equation}
where
\begin{align}
 K(t)&=\gamma(\mathcal E*k_s)(t)C_v+\gamma(\mathcal E*k_\ell')(t)C_u-\varepsilon R_P(t)\mathcal P\qquad\text{and}\nonumber\\
 F(t)&=R_P(t)x_0-\gamma(\mathcal E*f_0)(t)+\gamma(\mathcal E*k_\ell)(t)Bu_0.\label{F}
\end{align}
These identities follow for strong solutions and extend by density using \eqref{qrep} and \eqref{f0} on finite intervals. Extend all functions by zero to negative times and take convolutions on $\R$.

\smallskip\noindent\textit{Step 2. Norm integrability and forcing estimates.}
For every $r\in[0,\alpha)$, Lemma~\ref{lem:k} gives $\int_0^\infty(1+t)^r|k_\ell'(t)|dt<\infty$. Exponential stability of $R_P$ yields
\begin{equation}\label{Kmoment}
 \int_\R(1+|s|)^r\norm{K(s)}_{\Lop(\Hc)}ds<\infty.
\end{equation}
This is Bochner integrability in operator norm. Indeed for $\psi\in L^1(\R)$, the strong convolution $\mathcal E*\psi$ is norm continuous by
\[\norm{(\mathcal E*\psi)(t+h)-(\mathcal E*\psi)(t)}\leq\norm{\mathcal E}_\infty\norm{\psi(\cdot+h)-\psi}_1.\]
Also $\mathcal P$ maps $\Hc$ boundedly into $D(\mathcal A_P)$ with its graph norm, because $P$ localizes the spectrum of $A$ to a bounded interval. Thus $R_P(t)\mathcal P$ is norm continuous on $t\geq0$. This gives Bochner measurability of $K$.

For $t\geq1$, $\norm{f_0(t)}\leq Cp(t)\norm{q_0}_\M$ by regular variation. Split each convolution in \eqref{F} at $t/2$ in the integration variable $s$. On $[0,t/2]$, the exponential $e^{-\eta_P(t-s)}$ dominates any power of $t$, while $f_0$ is locally integrable and bounded for $s\geq1$. On $[t/2,t]$, $p(s)\leq Cp(t)$ by regular variation. The same reasoning applies to $k_\ell$, with the profile $k(1+t)$. Local integrability controls bounded times. Therefore
\begin{equation}\label{Fbound}
 \sup_{t\geq0}\frac{\norm{F(t)}_\Hc}{p(t)}\leq C\norm{U_0}_\X.
\end{equation}
For $q_0=0$, the sharper bound $\norm{F(t)}_\Hc\leq Ck(1+t)\norm{x_0}_\Hc$ holds.

\smallskip\noindent\textit{Step 3. Symbol invertibility without compactness.}
For $\omega\ne0$, define on $D(A)$
\begin{equation*}
 P_\nu(\omega)=A-\omega^2I+i\omega D+\gamma i\omega\widehat k(i\omega)B^*B,
\end{equation*}
where $\widehat k(i\omega)=\int(i\omega+\xi)^{-1}d\nu$. If a lower bound in $H$ fails, choose $u_n\in D(A)$ of norm one with $P_\nu(\omega)u_n\to0$. Taking imaginary parts of the inner product with $u_n$ and dividing by $\omega$ gives
\[\norm{D^{1/2}u_n}^2+\gamma\left(\int\frac{\xi}{\xi^2+\omega^2}d\nu\right)\norm{Bu_n}^2\to0.\]
The integral is strictly positive. Thus $Du_n,Bu_n\to0$, and $P_c(\omega)u_n\to0$, with $P_c(\omega)=A-\omega^2I+i\omega(D+B^*B)$. Condition (CO), by elimination of velocity in $(i\omega I-\mathcal A_c)x=(0,g)$, implies that $P_c(\omega)$ is invertible with bounded inverse on $H$. This contradicts normalization. Hence $\norm{P_\nu(\omega)u}\geq c_\omega\norm u$. Since $P_\nu(\omega)-A$ is bounded, this is also a graph-norm lower bound and the range is closed. The identity $P_\nu(\omega)^*=P_\nu(-\omega)$ with domain $D(A)$, and the same argument at $-\omega$, give a trivial adjoint kernel. The range is dense and therefore all of $H$. At zero frequency, the mechanical pencil reduces to the invertible operator $A$, since $i\omega\widehat k(i\omega)\to0$ as $\omega\to0$, even when $\widehat k(0)=+\infty$. Indeed, for $|\omega|\leq1$, we have $|\omega||i\omega+\xi|^{-1}\leq1$ on $(0,1]$ and $|\omega||i\omega+\xi|^{-1}\leq2(1+\xi)^{-1}$ on $(1,\infty)$. Dominated convergence then applies by (H1). In contrast, zero belongs to the approximate point spectrum of $\G$ by Remark~\ref{rem:zero}.

For an integrable function $\psi$ on $\R$, scalar or operator-valued, its Fourier transform is $\widehat\psi(\omega)=\int_\R e^{-i\omega t}\psi(t)dt$. This notation is used for $K$, $k_s$ and $k_\ell'$. For the kernel $k$ itself, $\widehat k$ always denotes the Stieltjes transform of Lemma~\ref{lem:k}. With this convention,
\begin{align}
 \widehat K(\omega)&=(i\omega I-\mathcal A_P)^{-1}Q(\omega)\qquad\text{with}\nonumber\\
 Q(\omega)&=\gamma\mathcal L[\widehat{k_s}(\omega)C_v+\widehat{k_\ell'}(\omega)C_u]-\varepsilon\mathcal P.\nonumber
\end{align}
Fubini is justified by integrable majorants. For $\omega\ne0$, integration by parts gives $\widehat{k_\ell'}(\omega)=i\omega\widehat{k_\ell}(\omega)$, with the latter integral understood oscillatory. The boundary terms vanish and $k_\ell'$ is integrable. The oscillatory integral $\widehat{k_\ell}(\omega)$ converges by Dirichlet's test, since $k_\ell$ is nonincreasing on $[2,\infty)$ and tends to zero. It is identified with the Stieltjes transform by Abel regularization. For $\varepsilon>0$, the double integral of $|e^{-(\varepsilon+i\omega+\xi)t}|$ with respect to $\nu(d\xi)\,dt$ equals $\int(\varepsilon+\xi)^{-1}d\nu$, which is finite by (H1). Fubini's theorem therefore gives
\[
 \int_0^\infty e^{-(\varepsilon+i\omega)t}k(t)\,dt=\widehat k(\varepsilon+i\omega).
\]
As $\varepsilon\downarrow0$, the left side tends to $\widehat{k_s}(\omega)+\widehat{k_\ell}(\omega)$ by Abel's theorem for convergent improper integrals. The right side tends to $\widehat k(i\omega)$ by dominated convergence, since $|\varepsilon+i\omega+\xi|^{-1}\leq C_\omega(1+\xi)^{-1}$ and (H1) holds. Hence $\widehat{k_s}(\omega)+\widehat{k_\ell}(\omega)=\widehat k(i\omega)$ for $\omega\neq0$. At zero, $\widehat{k_\ell'}(0)=0$.

Set $M_\omega=i\omega I-\mathcal A_P+Q(\omega)$ on $D(\mathcal A_P)$. Solving $M_\omega x=(f,g)$ eliminates $v=i\omega u-f$. For $\omega\ne0$ the remaining equation is $P_\nu(\omega)u=g+i\omega f+Df+\gamma\widehat{k_s}(\omega)B^*Bf$. At zero it is $Au=g+Df+\gamma\widehat{k_s}(0)B^*Bf$. Both right-hand sides lie in $H$. The preceding inverses yield $u\in D(A)$ and $v\in V$, with graph-norm bounds. Write $R_\omega=(i\omega I-\mathcal A_P)^{-1}$. Direct multiplication gives
\[(I+R_\omega Q(\omega))^{-1}=I-M_\omega^{-1}Q(\omega).\]
Thus $I+\widehat K(\omega)$ is invertible on all of $\Hc$. The Riemann--Lebesgue lemma gives $\widehat K(\omega)\to0$ in norm at infinity.

The operator-valued Wiener--Bochner--Phillips theorem \cite[Theorem~5, p.~417]{bp}, in its continuous convolution-algebra form \cite[Theorem~10.3]{bk}, applies in the unitized algebra $L^1(\R,\Lop(\Hc))$ of integrable operator-valued kernels. For the corresponding finite-dimensional convolution theory in weighted spaces, see \cite[Chapters~2 and~4]{gls}. The operator-valued inversion theorem yields a function $L_K\in L^1(\R,\Lop(\Hc))$ such that $I+L_K*$ inverts $I+K*$, in particular on the space $L^\infty(\R,\Hc)$. The zero extensions of $K,x,F$ satisfy \eqref{volterra} almost everywhere on the whole line: on $t<0$ the convolution vanishes because both factors are causal, and on $t\geq0$ it is the Volterra convolution. The extension of $x$ is bounded by contractivity. Fubini's theorem allows the application of the algebra inverse to this full-line equation.

\smallskip\noindent\textit{Step 4. Weighted inversion.}
Choose $\alpha/2<r<\alpha$. By \eqref{Kmoment}, $K\in\mathcal W_r$ with $\mathfrak B=\Lop(\Hc)$. Lemma~\ref{lem:weighted} gives $L_K\in\mathcal W_r$. Extend $p$ to $\R$ by $p(\tau)=\sqrt{k(1+|\tau|)}$. We claim that
\[
 p(t-s)\leq C_r(1+|s|)^rp(t),\qquad\text{for all }t\geq0\text{ and }s\in\R.
\]
If $|s|\leq t/2$, then $|t-s|\geq t/2$ and regular variation gives $p(t-s)\leq p(t/2)\leq Cp(t)$. If $|s|>t/2$, then $p(t-s)\leq p(0)$, and Potter bounds give $p(t)\geq c_r(1+t)^{-r}\geq c_r3^{-r}(1+|s|)^{-r}$, since $r>\alpha/2$. Since $F$ vanishes on negative times, the identity $x=F+L_K\star F$ and \eqref{Fbound} give
\[
 \norm{x(t)}_\Hc\leq\norm{F(t)}_\Hc+\int_\R\norm{L_K(s)}\norm{F(t-s)}_\Hc\,ds\leq C\bigl(1+C_r\norm{L_K}_r\bigr)p(t)\norm{U_0}_\X.
\]
Since $x$ is continuous on $[0,\infty)$, this pointwise bound holds for every $t\geq0$ and proves \eqref{mech}.

If $q_0=0$, the improved forcing bound and $r<\alpha$ give $\norm{F(t)}_\Hc\leq C_r(1+t)^{-r}\norm{x_0}_\Hc$ for $t\geq0$. The same argument, with the inequality $(1+|t-s|)^{-r}\leq(1+|s|)^r(1+t)^{-r}$, proves \eqref{mechimp}. Since $r>\alpha/2$, $(1+t)^{-r}=o(\sqrt{k(1+t)})$ by regular variation.
\end{proof}

\subsubsection{Generated memory and saturation}
The decay of the mechanical component now controls the memory that it generates. Write $q=q_{\mathrm{her}}+q_{\mathrm{gen}}$, where $q_{\mathrm{her}}(t,\xi)=e^{-\xi t}q_0(\xi)$ and $q_{\mathrm{gen}}(t,\xi)=\int_0^t e^{-\xi(t-s)}Bv(s)ds$.
\begin{proposition}\label{prop:memupper}
Under (HF) and (CO), for every $U_0\in\X$ and $t\geq0$,
\begin{equation*}
 \norm{q_{\mathrm{gen}}(t)}_\M^2\leq C k(1+t)\norm{U_0}_\X^2.
\end{equation*}
\end{proposition}
\begin{proof}
On $0<\xi\leq1$, integration by parts gives
\begin{equation}\label{qparts}
 q_{\mathrm{gen}}(t,\xi)=Bu(t)-e^{-\xi t}Bu_0-\xi\int_0^t e^{-\xi(t-s)}Bu(s)ds.
\end{equation}
By Lemma~\ref{lem:mechanical}, $\norm{Bu(s)}\leq Cp(s)\norm{U_0}_\X$. For $t\geq2$, split the last integral into $I_1(t,\xi)$, over $[0,t/2]$, and $I_2(t,\xi)$, over $[t/2,t]$. Since $p$ is bounded, $\norm{I_1(t,\xi)}\leq C\xi e^{-\xi t/2}\,t\norm{U_0}_\X$. The inequality $\xi^2e^{-\xi t}\leq Ct^{-2}e^{-\xi t/2}$ gives
\[
 \int_{(0,1]}\norm{I_1(t,\xi)}^2d\nu\leq C\,k(t/2)\norm{U_0}_\X^2\leq Ck(1+t)\norm{U_0}_\X^2.
\]
On $[t/2,t]$, use $p(s)\leq Cp(t)$ and $\xi\int_{t/2}^t e^{-\xi(t-s)}ds\leq1$, so that $\norm{I_2(t,\xi)}\leq Cp(t)\norm{U_0}_\X$. Since $\nu((0,1])<\infty$, integration yields
\[
 \int_{(0,1]}\norm{q_{\mathrm{gen}}(t,\xi)}^2d\nu\leq C[p(t)^2+k(t/2)]\norm{U_0}_\X^2\leq Ck(1+t)\norm{U_0}_\X^2.
\]
For $\xi>1$, use the original convolution with $Bv$. On $[0,t/2]$ the bound is $Ce^{-\xi t/2}\norm{U_0}_\X/\xi$, and on $[t/2,t]$ it is $Cp(t)\norm{U_0}_\X/\xi$. Since $e^{-t/2}\leq Cp(t)$, the resulting bound is $Cp(t)\norm{U_0}_\X/\xi$. Integrate using $\int_1^\infty\xi^{-2}d\nu<\infty$. On bounded times the identity $q_{\mathrm{gen}}=q-q_{\mathrm{her}}$ and contractivity give the result, since $k(1+t)$ is bounded below there.
\end{proof}
\begin{proposition}[Direct comparison of evolutions]\label{prop:comparison}
Under (HF) and (CO), define
\[\mathcal S(t)(u_0,v_0,q_0)=(0,0,S_\nu(t)q_0).\]
Then, uniformly in $w$,
\begin{equation}\label{comparison}
 \norm{T(t)-\mathcal S(t)}_{\Lop(\X_w,\X)}\leq C\sqrt{k(1+t)},\qquad\text{for all }t\geq0.
\end{equation}
In particular,
\begin{equation}\label{normdiff}
 \left|\norm{T(t)}_{\Lop(\X_w,\X)}-\sqrt{\rho_w(t)}\right|\leq C\sqrt{k(1+t)}.
\end{equation}
\end{proposition}
\begin{proof}
The difference is exactly $(u(t),v(t),q_{\mathrm{gen}}(t))$. Lemma~\ref{lem:mechanical}, Proposition~\ref{prop:memupper} and the contractive embedding $\X_w\hookrightarrow\X$ give \eqref{comparison}. By Proposition~\ref{prop:aut}, $\norm{\mathcal S(t)}=\sqrt{\rho_w(t)}$. The reverse triangle inequality proves \eqref{normdiff}.
\end{proof}
\begin{proposition}[Exact saturation constant]\label{prop:sat}
Under (HF) and (CO), for $\alpha/2<r<\min(\alpha,1+\alpha/2)$ and $t\geq1$, set $\mathcal R(t)(u_0,v_0)=(0,0,-e^{-\xi t}Bu_0)$. Then
\begin{equation}\label{pureapprox}
 \norm{T(t)\iota-\mathcal R(t)}_{\Lop(\Hc,\X)}\leq C_r(1+t)^{-r}.
\end{equation}
Consequently \eqref{pureexact} holds, and
\begin{equation}\label{sat}
 \norm{T(t)\iota}_{\Lop(\Hc,\X)}^2\geq ck(1+t),\qquad\text{for all }t\geq0.
\end{equation}
\end{proposition}
\begin{proof}
For zero initial memory, \eqref{mechimp} gives the improved profile $p_r(t)=(1+t)^{-r}$ for displacement and velocity. On $0<\xi\leq1$, \eqref{qparts} gives
\[q(t,\xi)+e^{-\xi t}Bu_0=Bu(t)-\xi\int_0^t e^{-\xi(t-s)}Bu(s)ds.\]
For $t\geq2$, split the last integral at $t/2$ as in Proposition~\ref{prop:memupper}. The second part is bounded by $C_rp_r(t)\norm{x_0}_\Hc$ uniformly in $\xi$. For the first part, the inequality $\xi^2e^{-\xi t}\leq Ct^{-2}e^{-\xi t/2}$ gives
\[
 \Bigl(\int_{(0,1]}\norm{I_1(t,\xi)}^2d\nu\Bigr)^{1/2}\leq C_r\,t^{-1}\sqrt{k(t/2)}\int_0^{t/2}p_r(s)\,ds\,\norm{x_0}_\Hc.
\]
If $r<1$, the integral is at most $C_rt^{1-r}$ and $k$ is bounded. If $r\geq1$, the integral is at most $C\log(2+t)$, and Potter bounds give $t^{-1}\sqrt{k(t/2)}\log(2+t)\leq C_rt^{-r}$, since $r<1+\alpha/2$. In both cases the first part is bounded by $C_rp_r(t)\norm{x_0}_\Hc$ in $L^2_\nu((0,1];Y)$.

On $\xi>1$, retain the direct convolution with $Bv$. As in Proposition~\ref{prop:memupper}, $\norm{q(t,\xi)}\leq C_r p_r(t)\norm{x_0}_\Hc/\xi$. Also $e^{-\xi t}\leq C_r p_r(t)/\xi$ for $t\geq1$. Both terms are thus controlled in $L^2_\nu((1,\infty);Y)$ by $C_r p_r(t)\norm{x_0}_\Hc$, using $\int_1^\infty\xi^{-2}d\nu<\infty$. On $1\leq t\leq2$, contractivity and $k(2)<\infty$ give the required integrated bound. Together with \eqref{mechimp}, it proves \eqref{pureapprox}.

By definition of the energy norm,
\[\norm{\mathcal R(t)x_0}_\X^2=\gamma k(2t)\norm{Bu_0}_Y^2.\]
Since $A^{1/2}:V\to H$ is an onto isometry and the initial velocity may be taken zero,
\[\norm{\mathcal R(t)}^2=\gamma k(2t)\norm{BA^{-1/2}}^2.\]
The reverse triangle inequality yields
\[
 \left|\frac{\norm{T(t)\iota}}{\sqrt{k(2t)}}-\sqrt\gamma\norm{BA^{-1/2}}\right|
 \leq \frac{C_r(1+t)^{-r}}{\sqrt{k(2t)}}\longrightarrow0.
\]
The limit is positive because $B\ne0$ and $V$ is dense in $H$. This proves \eqref{pureexact}. Regular variation also gives
\[\lim_{t\to\infty}\frac{\norm{T(t)\iota}^2}{k(1+t)}=\gamma 2^{-\alpha}\norm{BA^{-1/2}}^2.\]
Thus \eqref{sat} holds for $t\geq t_0$. On $[0,t_0]$, $\norm{T(t)\iota}$ is nonincreasing by contractivity and $k(1+t)\leq k(1)$, so the constant can be adjusted independently of $w$.
\end{proof}

\subsubsection{Completion of the characterization proof}
\begin{proof}[Proof of Theorem~\ref{thm:main} and Corollary~\ref{cor:direct}]
Assume (HF) and (CO). The inherited memory satisfies $\norm{q_{\mathrm{her}}(t)}_\M^2\leq\rho_w(t)\norm{q_0}_{L^2(w\,d\nu;Y)}^2$. Lemma~\ref{lem:mechanical} and Proposition~\ref{prop:memupper} give
\[\norm{T(t)U_0}_\X^2\leq C[\rho_w(t)+k(1+t)]\norm{U_0}_{\X_w}^2.\]
For $q_0=0$ this also proves the upper bound in \eqref{pure}, whose lower bound is \eqref{sat}. For the main lower estimate write $\sigma_1=\sqrt{\rho_w(t)}$, $\sigma_2=\sqrt{k(1+t)}$ and $\Lambda=\norm{T(t)}_{\Lop(\X_w,\X)}$. Propositions~\ref{prop:comparison} and \ref{prop:sat} give $\sigma_1\leq\Lambda+C_1\sigma_2$ and $\Lambda\geq c_1\sigma_2$. Hence $\sigma_1\leq(1+C_1/c_1)\Lambda$ and $\sigma_2\leq\Lambda/c_1$. Squaring and adding proves the desired lower bound with a constant independent of $w$. For $\theta>0$, \eqref{rho} gives $\rho_{w_\theta}(t)\to0$ (Lemma~\ref{lem:poly} below). Therefore (ii) implies (iii), which implies (iv) by the isometric embedding $\iota$. Lemma~\ref{lem:obstruction} proves (iv) implies (i) by contraposition and gives \eqref{fail}. Proposition~\ref{prop:sat} proves \eqref{pureexact}. Finally \eqref{main} gives both directions of the direct transfer criterion, while \eqref{fail} excludes direct decay transfer if either condition fails.
\end{proof}

\subsection{Consequences: weights and optimal profiles}
Theorem~\ref{thm:main} reduces the decay problem to the comparison of $\rho_w(t)$ with $k(1+t)$.
\subsubsection{Characterization of weights and exact norm limits}
\begin{corollary}[Decay criterion and exact limit]\label{cor:weights}
For $\varepsilon>0$, set $m_w(\varepsilon)=\operatorname*{ess\,inf}_{0<\xi\leq\varepsilon}w(\xi)$ and define $m_w=\lim_{\varepsilon\downarrow0}m_w(\varepsilon)\in[1,+\infty]$. Under (HF) and (CO),
\[\lim_{t\to\infty}\norm{T(t)}_{\Lop(\X_w,\X)}^2=m_w^{-1},\]
with $1/(+\infty)=0$. Uniform decay for an admissible weight is therefore equivalent to (HF), (CO) and $m_w=+\infty$. Moreover, if $k(1+t)=o(\rho_w(t))$, then
\begin{equation}\label{ratio}
 \lim_{t\to\infty}\frac{\norm{T(t)}_{\Lop(\X_w,\X)}^2}{\rho_w(t)}=1.
\end{equation}
\end{corollary}
\begin{proof}
Formula \eqref{rho} yields
\[\frac{e^{-2\varepsilon t}}{m_w(\varepsilon)}\leq\rho_w(t)\leq\max\{m_w(\varepsilon)^{-1},e^{-2\varepsilon t}\}.\]
The sets in question have positive measure by (H2). In the lower bound let $\varepsilon\downarrow0$ for fixed $t$. In the upper bound let first $t\to\infty$ and then $\varepsilon\downarrow0$. This proves $\rho_w(t)\to m_w^{-1}$. By \eqref{normdiff} and $k(1+t)\to0$, the squared semigroup norm has the same limit. If a mechanical condition fails, \eqref{fail} excludes decay. Dividing \eqref{normdiff} by $\sqrt{\rho_w(t)}$ proves \eqref{ratio} under the stated dominance condition.
\end{proof}
In particular, $\norm{T(t)}_{\Lop(\X)}=1$ for all $t\geq0$: under the mechanical conditions the norm tends to one and is nonincreasing by contractivity, and otherwise use \eqref{fail}. Under (HF) and (CO), however, $T(t)$ is strongly stable on $\X$. Indeed, for $\theta>0$, the space $\X_{w_\theta}$ is dense in $\X$, by truncation of the memory to $[1/n,n]$, and $m_{w_\theta}=+\infty$. The first assertion of the corollary gives convergence to zero on this dense subspace, and contractivity extends it to all of $\X$.

\subsubsection{Exact saturation constant on weighted spaces}
Let $\Pi_m(u_0,v_0,q_0)=(u_0,v_0)$ be the mechanical projection and $\iota_\nu q_0=(0,0,q_0)$ the diffusive injection.
\begin{proposition}[Asymptotic decomposition]\label{prop:decomp}
Assume (HF) and (CO). Let $w$ be an admissible weight with $m_w=+\infty$. Then
\begin{equation}\label{decomp}
 \lim_{t\to\infty}\frac{\norm{T(t)-\mathcal S(t)-\mathcal R(t)\Pi_m}_{\Lop(\X_w,\X)}}{\sqrt{k(1+t)}}=0.
\end{equation}
If moreover $\rho_w(t)=o(k(1+t))$, then
\begin{equation}\label{satweighted}
 \lim_{t\to\infty}\frac{\norm{T(t)}_{\Lop(\X_w,\X)}^2}{k(2t)}=\gamma\norm{BA^{-1/2}}_{\Lop(H,Y)}^2.
\end{equation}
\end{proposition}
The convergence in \eqref{decomp} is obtained for each fixed weight. Its rate depends on $w$ through $m_w(\delta)$, in contrast with the constants of Theorem~\ref{thm:main}, which are uniform over all admissible weights.
\begin{proof}
Let $U_0=(x_0,q_0)\in\X_w$. Since $\mathcal S(t)\iota x_0=0$, linearity gives
\[
 (T(t)-\mathcal S(t)-\mathcal R(t)\Pi_m)U_0=\bigl(T(t)\iota-\mathcal R(t)\bigr)x_0+\bigl(T(t)-\mathcal S(t)\bigr)\iota_\nu q_0.
\]
By \eqref{pureapprox}, the first term is bounded by $C_r(1+t)^{-r}\norm{x_0}_\Hc$ for $t\geq1$, with $\alpha/2<r<\min(\alpha,1+\alpha/2)$. Since $r>\alpha/2$, this is $o(\sqrt{k(1+t)})\norm{U_0}_{\X_w}$.

For the second term fix $\delta\in(0,1]$ and write $q_0=q_0^{<}+q_0^{\geq}$, with $q_0^{<}=\mathbf1_{(0,\delta)}q_0$. Since $w\geq m_w(\delta)$ $\nu$-almost everywhere on $(0,\delta)$,
\[
 \norm{q_0^{<}}_\M\leq m_w(\delta)^{-1/2}\norm{q_0}_{L^2(w\,d\nu;Y)}.
\]
Proposition~\ref{prop:comparison} with the weight $w=1$ gives
\[
 \norm{(T(t)-\mathcal S(t))\iota_\nu q_0^{<}}_\X\leq C\sqrt{k(1+t)}\,m_w(\delta)^{-1/2}\norm{q_0}_{L^2(w\,d\nu;Y)},
\]
with $C$ independent of $\delta$.

Consider now the datum $\iota_\nu q_0^{\geq}$, for which $x_0=0$ and $q_0^{\geq}$ vanishes on $(0,\delta)$. The forcing term of \eqref{f0} satisfies, for $t\geq1$,
\[
 \norm{f_0(t)}_Y\leq\Bigl(\int_{[\delta,\infty)}e^{-2\xi t}d\nu\Bigr)^{1/2}\norm{q_0}_\M\leq e^{-\delta(t-1)}\sqrt{k(2)}\,\norm{q_0}_\M.
\]
On $(0,1)$ it is bounded by $\sqrt{k(2t)}\norm{q_0}_\M$, which is integrable. Since $x_0=0$, the forcing of \eqref{F} reduces to $F=-\gamma\mathcal E*f_0$. The exponential decay of $R_P$ and of $f_0$ gives
\[
 \sup_{t\geq0}(1+t)^r\norm{F(t)}_\Hc\leq C_{\delta,r}\norm{q_0}_\M.
\]
The weighted inversion argument that proves \eqref{mechimp} uses only this bound on $F$. It therefore gives
\[
 \norm{x(t)}_\Hc\leq C_{\delta,r}(1+t)^{-r}\norm{q_0}_\M,\qquad\text{for all }t\geq0.
\]
Since $u_0=0$, identity \eqref{qparts} contains no term in $u_0$. The estimates in the proof of Proposition~\ref{prop:sat} then apply with $p_r(t)=(1+t)^{-r}$ and give
\[
 \norm{q_{\mathrm{gen}}(t)}_\M\leq C_{\delta,r}(1+t)^{-r}\norm{q_0}_\M,\qquad\text{for all }t\geq1.
\]
The difference $(T(t)-\mathcal S(t))\iota_\nu q_0^{\geq}$ equals $(x(t),q_{\mathrm{gen}}(t))$. Hence its norm is bounded by $C_{\delta,r}(1+t)^{-r}\norm{q_0}_{L^2(w\,d\nu;Y)}$.

Combining both parts, we obtain for every $\delta\in(0,1]$
\[
 \limsup_{t\to\infty}\frac{\norm{T(t)-\mathcal S(t)-\mathcal R(t)\Pi_m}_{\Lop(\X_w,\X)}}{\sqrt{k(1+t)}}\leq C\,m_w(\delta)^{-1/2}.
\]
Letting $\delta\downarrow0$ and using $m_w=+\infty$ proves \eqref{decomp}.

Assume now $\rho_w(t)=o(k(1+t))$. Then $m_w=+\infty$ by Corollary~\ref{cor:weights}, since $k(1+t)\to0$. Proposition~\ref{prop:aut} gives $\norm{\mathcal S(t)}_{\Lop(\X_w,\X)}=\sqrt{\rho_w(t)}$. The proof of Proposition~\ref{prop:sat} gives $\norm{\mathcal R(t)\Pi_m}_{\Lop(\X_w,\X)}=\sqrt{\gamma k(2t)}\,\norm{BA^{-1/2}}$. Regular variation gives $k(1+t)\leq Ck(2t)$ for large $t$. By \eqref{decomp},
\[
 \norm{T(t)}_{\Lop(\X_w,\X)}\leq\sqrt{\gamma k(2t)}\,\norm{BA^{-1/2}}+o\bigl(\sqrt{k(2t)}\bigr).
\]
Since $\iota$ is isometric into $\X_w$, we also have $\norm{T(t)}_{\Lop(\X_w,\X)}\geq\norm{T(t)\iota}_{\Lop(\Hc,\X)}$. The limit \eqref{pureexact} gives the matching lower bound and proves \eqref{satweighted}.
\end{proof}

The assumption $m_w=+\infty$ cannot be removed from Proposition~\ref{prop:decomp}.
\begin{remark}[Unweighted initial memory]\label{rem:mwinf}
Let $H=Y=\mathbb C$, $A=D=B=\gamma=1$ and $\nu(d\xi)=e^{-\xi}d\xi$, so that $k(t)=(1+t)^{-1}$ and (H1)--(H2) hold with $\alpha=1$. Take $w=1$. For $z\in(0,1)$, consider the datum $U_z=(0,0,q_z)$ defined by
\[
 q_z=\frac{\mathbf 1_{(0,z]}}{\sqrt{\gamma(1-e^{-z})}},
\]
which has norm one in $\X$. Let $u_z$ be the corresponding displacement. The Laplace transform of $u_z$ is given by
\[
 \widehat u_z(s)=-\frac{\gamma\int(s+\xi)^{-1}q_z(\xi)\,\nu(d\xi)}{s^2+s+1+\gamma s\widehat k(s)},\qquad\text{for all }s>0.
\]
At $s=z$, the substitution $\xi=zy$ gives $\int(z+\xi)^{-1}q_z\,d\nu=(\gamma(1-e^{-z}))^{-1/2}\int_0^1e^{-zy}(1+y)^{-1}dy$. Since $z\widehat k(z)\to0$, we obtain
\[
 \lim_{z\downarrow0}\sqrt z\,\widehat u_z(z)=-\sqrt\gamma\,\log2\neq0.
\]
If \eqref{decomp} held for $w=1$, then $\sigma(t)=\sup_z|u_z(t)|$ would satisfy $\sigma(t)=o((1+t)^{-1/2})$, because $\mathcal S(t)U_z$ and $\mathcal R(t)\Pi_mU_z$ have no mechanical component. Splitting bounded and large times would then give $\sqrt z\int_0^\infty e^{-zt}\sigma(t)\,dt\to0$, which contradicts the preceding limit. Initial memory concentrated near the zero relaxation frequency thus generates mechanical motion of the saturation order.
\end{remark}

In the critical regime Theorem~\ref{thm:main} gives the order $\rho_w(t)+k(1+t)$, which need not be that of $k(1+t)$ alone. Moreover, normalized ratios need not converge.
\begin{remark}[Critical regime]\label{rem:critical}
Let $H=Y=\mathbb C$, $A=D=B=1$ and $\gamma=1/50$. Set
\[
 L(t)=\exp\Bigl(\frac{\log100}{2}\bigl(1+\sin\log\log(e^e+t)\bigr)\Bigr),
\]
which is slowly varying because $\log\log(e^e+at)-\log\log(e^e+t)\to0$ for every $a>0$. Moreover $1\leq L\leq100$, $\liminf_{t\to\infty}L(t)=1$ and $\limsup_{t\to\infty}L(t)=100$. The measure $\nu(d\xi)=e^{-\xi}L(1/\xi)d\xi$ satisfies (H1)--(H2) with $\alpha=1$ and $c_\nu=1$, so that $k(t)\sim L(t)/t$ by Lemma~\ref{lem:k}. Take $w(\xi)=1+\xi^{-1}$, that is $\theta=1/2=\alpha/2$. Lemma~\ref{lem:poly} gives $\rho_w(t)\sim(2et)^{-1}$, and Proposition~\ref{prop:decomp} applies since $m_w=+\infty$. The operators $\mathcal S(t)$ and $\mathcal R(t)\Pi_m$ act on orthogonal components of $\X_w$. For such a row operator, $\norm{S_1+S_2}^2=\norm{S_1S_1^*+S_2S_2^*}$. Hence the squared norm of their sum lies between $\max\{\rho_w(t),\gamma k(2t)\}$ and $\rho_w(t)+\gamma k(2t)$. With $Q(t)=\norm{T(t)}_{\Lop(\X_w,\X)}^2/k(1+t)$ and $\gamma k(2t)/k(1+t)\to1/100$, we obtain
\[
 \max\Bigl\{\frac1{2eL(t)},\frac1{100}\Bigr\}+o(1)\leq Q(t)\leq\frac1{2eL(t)}+\frac1{100}+o(1).
\]
Along times where $L=1$, the lower limit of $Q$ is at least $1/(2e)>0.18$. Along times where $L=100$, the upper limit is at most $1/(200e)+1/100<0.012$. Therefore $Q(t)$ has no limit. The ratio $\norm{T(t)}_{\Lop(\X_w,\X)}^2/(\rho_w(t)+k(1+t))$ has no limit either. Indeed, $\rho_w(t)/k(1+t)=1/(2eL(t))+o(1)$, so this ratio equals $Q(t)/(1+1/(2eL(t)))+o(1)$. It is at least $1/(2e+1)+o(1)>0.15$ along times where $L=1$, and at most $Q(t)<0.012$ along times where $L=100$.
\end{remark}

\subsubsection{Polynomial weights and exact critical threshold}
For $\theta\geq0$, set $w_\theta(\xi)=(1+\xi^{-1})^{2\theta}$, $\X_\theta=\X_{w_\theta}$ and $\rho_\theta=\rho_{w_\theta}$.
\begin{lemma}[Exact polynomial profile constant]\label{lem:poly}
There are $c_\theta,C_\theta>0$ such that
\[c_\theta(1+t)^{-2\theta}\leq\rho_\theta(t)\leq C_\theta(1+t)^{-2\theta},\qquad\text{for all }t\geq0.\]
For $\theta>0$,
\begin{equation}\label{rhoexact}
 \lim_{t\to\infty}t^{2\theta}\rho_\theta(t)=(\theta/e)^{2\theta}.
\end{equation}
\end{lemma}
\begin{proof}
If $\theta=0$, $\rho_0(t)=1$. Otherwise, the substitution $s=t\xi$ gives
\[t^{2\theta}\rho_\theta(t)=\esssup_{s>0} e^{-2s}\left(\frac{s}{1+s/t}\right)^{2\theta},\]
where the essential supremum is taken with respect to the image of $\nu$. The expression is bounded above by the maximum of $f_\theta(s)=e^{-2s}s^{2\theta}$, attained at $s=\theta$ with value $(\theta/e)^{2\theta}$. On any interval $(a,b]$ with $0<a<\theta<b$, convergence to $f_\theta$ is uniform, and
\[\nu((a/t,b/t])\sim(c_\nu/\alpha)(b^\alpha-a^\alpha)t^{-\alpha}L(t)>0\]
for sufficiently large $t$ by (H2), even for atomic measures. The lower limit is at least $\min_{[a,b]}f_\theta$. Let $a,b$ tend to $\theta$ to obtain \eqref{rhoexact}. On bounded times a fixed positive-measure interval bounded away from zero gives a positive lower bound, and $\rho_\theta\leq1$.
\end{proof}
\begin{corollary}[Saturation law for regular variation]\label{cor:poly}
Under (HF) and (CO), for every $\theta\geq0$ there are $c_\theta,C_\theta>0$ such that
\begin{equation}\label{polyfinal}
 c_\theta\Phi_\theta(t)\leq\norm{T(t)}_{\Lop(\X_\theta,\X)}^2\leq C_\theta\Phi_\theta(t),\qquad\text{where}\quad \Phi_\theta(t)=(1+t)^{-2\theta}+k(1+t).
\end{equation}
For $2\theta<\alpha$, direct transfer holds. More precisely, for $0<2\theta<\alpha$,
\[\lim_{t\to\infty}t^{2\theta}\norm{T(t)}_{\Lop(\X_\theta,\X)}^2=(\theta/e)^{2\theta}.\]
For $2\theta>\alpha$ the squared norm saturates at the order $k(1+t)$. More precisely,
\[
 \lim_{t\to\infty}\frac{\norm{T(t)}_{\Lop(\X_\theta,\X)}^2}{k(2t)}=\gamma\norm{BA^{-1/2}}^2.
\]
In particular, for $L\equiv1$ and $2\theta>\alpha$,
\[
 \lim_{t\to\infty}t^\alpha\norm{T(t)}_{\Lop(\X_\theta,\X)}^2=\frac{\gamma c_\nu\Gamma(\alpha)}{2^\alpha}\norm{BA^{-1/2}}^2.
\]
At $2\theta=\alpha$, direct transfer holds if and only if $L$ is bounded above at infinity. For $L\equiv1$, the optimal squared-norm rate is $(1+t)^{-\min(2\theta,\alpha)}$.
\end{corollary}
\begin{proof}
Apply Theorem~\ref{thm:main}, Lemma~\ref{lem:poly} and \eqref{kasym}. Potter bounds imply that powers with strictly positive exponent dominate slowly varying functions and their reciprocals. At equality of exponents, Corollary~\ref{cor:direct} reduces to boundedness of $L$ at infinity. Bounded times cause no difficulty by the positive lower bound in Lemma~\ref{lem:poly} and continuity of $k(1+t)$. For strict subcriticality, $k(1+t)=o(\rho_\theta(t))$, so \eqref{ratio} and \eqref{rhoexact} give the constant. For $2\theta>\alpha$, Potter bounds give $\rho_\theta(t)=o(k(1+t))$, and Proposition~\ref{prop:decomp} gives the exact limit. Then \eqref{kasym} gives the constant for $L\equiv1$. The matching lower bounds establish optimality.
\end{proof}

\begin{proposition}[Exact constant at the critical threshold]\label{prop:criticalconstant}
Assume (HF) and (CO), let $2\theta=\alpha$, and suppose that $L(t)\to\ell\in(0,\infty)$. Set $m_\alpha=(\alpha/(2e))^\alpha$ and $\kappa=\gamma\norm{BA^{-1/2}}^2$. Then
\begin{equation}\label{critexact}
 \lim_{t\to\infty}t^\alpha\norm{T(t)}_{\Lop(\X_\theta,\X)}^2=\Lambda_*,
\end{equation}
where $\Lambda_*>m_\alpha$ is the unique solution of
\begin{equation}\label{critroot}
 1=\kappa c_\nu\ell\int_0^\infty
 \frac{e^{-2s}s^{\alpha-1}}{\Lambda_*-e^{-2s}s^\alpha}\,ds.
\end{equation}
In particular, this constant is strictly larger than each of $m_\alpha$ and $\kappa c_\nu\ell\Gamma(\alpha)/2^\alpha$, and strictly smaller than their sum.
\end{proposition}
\begin{proof}
Since $\theta=\alpha/2>0$, the critical polynomial weight satisfies $m_{w_\theta}=+\infty$, so Proposition~\ref{prop:decomp} applies. Write $C=BA^{-1/2}$, $e_t(\xi)=e^{-t\xi}$ and $a_t=e_t^2/w_\theta$. By \eqref{decomp} and \eqref{kasym},
\[
 t^{\alpha/2}\norm{T(t)-\mathcal S(t)-\mathcal R(t)\Pi_m}_{\Lop(\X_\theta,\X)}\longrightarrow0.
\]
Under the isometries $u_0\mapsto A^{1/2}u_0$ and $q_0\mapsto\sqrt{\gamma w_\theta}\,q_0$ on the initial space, and $q\mapsto\sqrt\gamma\,q$ on the target memory space, the dominant operator is the row operator with components $-\sqrt\gamma\,e_t C$ and multiplication by $e_t/\sqrt{w_\theta}$ (the velocity component vanishes). Its squared norm is
\[
 \norm{M_{a_t}\otimes I_Y+\gamma(e_t\otimes e_t)\otimes CC^*}
 =\norm{M_{a_t}+\kappa(e_t\otimes e_t)}_{\Lop(L^2_\nu)}.
\]
Here $M_{a_t}$ denotes multiplication and $(e_t\otimes e_t)f=\ip{f}{e_t}e_t$. For the equality, the upper bound follows from $0\leq CC^*\leq\norm C^2 I_Y$. Testing on simple tensors with unit vectors in $Y$ for which $\ip{CC^*y}{y}\to\norm C^2$ gives the reverse bound by the variational characterization of the norm of a positive operator.

Put $\Lambda_t=t^\alpha\norm{M_{a_t}+\kappa(e_t\otimes e_t)}$ and $b_t(s)=e^{-2s}(s/(1+s/t))^\alpha$. Since $0\leq t^\alpha a_t(\xi)=b_t(t\xi)\leq m_\alpha$, for any $\lambda>m_\alpha$ the positive operator $\lambda I-t^\alpha M_{a_t}$ is invertible. Conjugating the inequality $t^\alpha(M_{a_t}+\kappa(e_t\otimes e_t))\leq\lambda I$ by its inverse square root shows that
\[
 \Lambda_t\leq\lambda\quad\Longleftrightarrow\quad
 F_t(\lambda):=\kappa\int_0^\infty\frac{e^{-2s}}{\lambda-b_t(s)}\,\mu_t(ds)\leq1,
\]
where $\mu_t(E)=t^\alpha\nu(E/t)$ for Borel subsets $E$ of $(0,\infty)$. Indeed, the conjugated rank-one operator has norm $\kappa t^\alpha\int e_t^2/(\lambda-t^\alpha a_t)\,d\nu$.

By (H2), for every $r>0$, $\mu_t((0,r])\to(c_\nu\ell/\alpha)r^\alpha$. Extend these measures by zero at $0$. Their restrictions to each compact interval $[0,R]$ converge weakly to the measure $c_\nu\ell s^{\alpha-1}ds$ restricted to that interval, by convergence of the distribution functions to a continuous limit. Also $b_t\to b$ uniformly on compact intervals, where $b(s)=e^{-2s}s^\alpha$. For each fixed $\lambda>m_\alpha$, the denominators are bounded below by $\lambda-m_\alpha>0$. The tails are controlled by
\[
 \int_{(R,\infty)}e^{-2s}\mu_t(ds)
 \leq e^{-R}\int_0^\infty e^{-s}\mu_t(ds)
 =e^{-R}t^\alpha k(t),
\]
which is bounded by a constant times $e^{-R}$ for all sufficiently large $t$, by \eqref{kasym}. The limiting measure has the same exponential tail bound with a finite constant. Taking $t\to\infty$ and then $R\to\infty$ therefore gives
\[
 F_t(\lambda)\longrightarrow F(\lambda):=\kappa c_\nu\ell\int_0^\infty
 \frac{e^{-2s}s^{\alpha-1}}{\lambda-b(s)}\,ds.
\]
The function $F$ is continuous and strictly decreasing on $(m_\alpha,\infty)$, tends to zero at infinity, and tends to infinity as $\lambda\downarrow m_\alpha$. The last assertion follows because $b$ has a nondegenerate maximum at $s=\alpha/2$, with $b''(\alpha/2)=-4m_\alpha/\alpha<0$, and the numerator is positive there. Thus \eqref{critroot} has a unique solution. For any $m_\alpha<\lambda_-<\Lambda_*<\lambda_+$, one has $F_t(\lambda_-)>1>F_t(\lambda_+)$ for sufficiently large $t$. The preceding operator inequality yields $\lambda_-<\Lambda_t\leq\lambda_+$. Hence $\Lambda_t\to\Lambda_*$. The first display and the reverse triangle inequality prove \eqref{critexact}.

Finally, set $g=\kappa c_\nu\ell\Gamma(\alpha)/2^\alpha$. Since $0<b(s)\leq m_\alpha$ for $s>0$, with equality only at $s=\alpha/2$, one has $g/\lambda<F(\lambda)<g/(\lambda-m_\alpha)$ for $\lambda>m_\alpha$. At $\lambda=\Lambda_*$ these inequalities give $\max(m_\alpha,g)<\Lambda_*<m_\alpha+g$.
\end{proof}

\subsubsection{Logarithmic corrections at the threshold}
At the threshold $2\theta=\alpha$, the slowly varying factor $L$ decides direct transfer. If $L(t)=(\log t)^\beta$ for large $t$, $\beta\in\R$, the optimal profile is
\[\Phi_{\alpha,\beta,\theta}(t)=(1+t)^{-2\theta}+(1+t)^{-\alpha}[\log(2+t)]^\beta.\]
The following table records orders up to multiplicative constants.
\begin{center}
\begin{tabular}{lll}
\hline
Regime & Squared-norm profile & Direct transfer\\
\hline
$2\theta<\alpha$ & $t^{-2\theta}$ & Yes\\
$2\theta>\alpha$ & $t^{-\alpha}(\log t)^\beta$ & No\\
$2\theta=\alpha,\ \beta\leq0$ & $t^{-\alpha}$ & Yes\\
$2\theta=\alpha,\ \beta>0$ & $t^{-\alpha}(\log t)^\beta$ & No\\
\hline
\end{tabular}
\end{center}

\subsubsection{An intrinsic critical weight}
\begin{proposition}\label{prop:critweight}
The admissible weight
\begin{equation*}
 w_{\mathrm{crit}}(\xi)=1+\frac{1}{k(1+\xi^{-1})}
\end{equation*}
satisfies $ck(1+t)\leq\rho_{w_{\mathrm{crit}}}(t)\leq Ck(1+t)$ for all $t\geq0$. Under (HF) and (CO) it realizes direct transfer at the saturation order.
\end{proposition}
\begin{proof}
Since $0<k(1+\xi^{-1})\leq k(1)$, the reciprocal of the weight is bounded above and below by constant multiples of $k(1+\xi^{-1})$. For large $t$, restrict the essential supremum to $(1/t,2/t]$ of positive measure by (H2). There $e^{-2\xi t}\geq e^{-4}$ and $k(1+\xi^{-1})\geq k(1+t)$. For the upper estimate, monotonicity suffices when $\xi t\leq1$. If $\xi t\geq1$ and $t\geq1$, set $a=1+t$, $b=1+\xi^{-1}$. Potter bounds extended to $1\leq b\leq a$ by positivity and continuity on compact sets give $k(b)/k(a)\leq C(a/b)^{\alpha+\delta}$ for every $\delta>0$. Since $a/b\leq2\xi t$, the exponential factor absorbs this power. On bounded times use a fixed positive-measure interval bounded away from zero and $k(1+t)>0$. In particular, $w_{\mathrm{crit}}(\xi)\sim\xi^{-\alpha}/[c_\nu\Gamma(\alpha)L(1/\xi)]$ near zero.
\end{proof}
\begin{corollary}[Intrinsic critical constant]\label{cor:intrinsic}
Assume (HF) and (CO). Set $m_\alpha=(\alpha/(2e))^\alpha$ and $\kappa=\gamma\norm{BA^{-1/2}}^2$. Then
\[
 \lim_{t\to\infty}\frac{\rho_{w_{\mathrm{crit}}}(t)}{k(t)}=m_\alpha
 \quad\text{and}\quad
 \lim_{t\to\infty}\frac{\norm{T(t)}_{\Lop(\X_{w_{\mathrm{crit}}},\X)}^2}{k(t)}=\Lambda_{\mathrm{int}},
\]
where $\Lambda_{\mathrm{int}}>m_\alpha$ is the unique solution of
\begin{equation}\label{intrinsicroot}
 1=\frac{\kappa}{\Gamma(\alpha)}\int_0^\infty\frac{e^{-2s}s^{\alpha-1}}{\Lambda_{\mathrm{int}}-e^{-2s}s^\alpha}\,ds.
\end{equation}
Moreover, $\max(m_\alpha,\kappa2^{-\alpha})<\Lambda_{\mathrm{int}}<m_\alpha+\kappa2^{-\alpha}$. In particular, the normalized constant depends only on $\alpha$ and $\kappa$, without any convergence assumption on $L$.
\end{corollary}
\begin{proof}
Set $b_t(s)=e^{-2s}/(k(t)w_{\mathrm{crit}}(s/t))$, $b(s)=e^{-2s}s^\alpha$ and $\mu_t(E)=\nu(E/t)/k(t)$ for Borel subsets $E$ of $(0,\infty)$. Since $1/w_{\mathrm{crit}}(s/t)=k(1+t/s)/(1+k(1+t/s))$, we have
\[
 b_t(s)=\frac{e^{-2s}k(1+t/s)}{k(t)\bigl(1+k(1+t/s)\bigr)}.
\]
The uniform convergence theorem gives $b_t\to b$ uniformly on compact subsets of $(0,\infty)$. Fix $0<\delta<\alpha$. Potter bounds give $b_t(s)\leq Cs^{\alpha-\delta}$ for $0<s\leq1$. The extended Potter bounds in the proof of Proposition~\ref{prop:critweight}, applied to $k(1+t/s)/k(1+t)$, give $b_t(s)\leq Ce^{-2s}s^{\alpha+\delta}$ for $s\geq1$. Both bounds hold for sufficiently large $t$. Hence $\sup_{s>0}|b_t(s)-b(s)|\to0$. By (H2), every interval $(r_1/t,r_2/t]$ with $0<r_1<r_2$ has positive $\nu$-measure for sufficiently large $t$. Since $\rho_{w_{\mathrm{crit}}}(t)/k(t)$ is the $\nu$-essential supremum of $\xi\mapsto b_t(t\xi)$, it converges to $\sup b=m_\alpha$.

By (H2) and \eqref{kasym}, $\mu_t((0,r])\to r^\alpha/\Gamma(1+\alpha)$ for every $r>0$. As in the proof of Proposition~\ref{prop:criticalconstant}, the restrictions of $\mu_t$ to each compact interval converge weakly to the measure $s^{\alpha-1}ds/\Gamma(\alpha)$. The tails satisfy
\[
 \int_{(R,\infty)}e^{-2s}\mu_t(ds)\leq e^{-R}\int_0^\infty e^{-s}\mu_t(ds)=e^{-R}.
\]
Since $w_{\mathrm{crit}}(\xi)\to\infty$ as $\xi\downarrow0$, we have $m_{w_{\mathrm{crit}}}=+\infty$ and Proposition~\ref{prop:decomp} applies. Its remainder is $o(\sqrt{k(1+t)})=o(\sqrt{k(t)})$. With $e_t(\xi)=e^{-t\xi}$ and $a_t=e_t^2/w_{\mathrm{crit}}$, the rank-one reduction in the proof of Proposition~\ref{prop:criticalconstant} reduces the claim to the convergence of $\Lambda_t=\norm{M_{a_t}+\kappa(e_t\otimes e_t)}/k(t)$. For fixed $\lambda>m_\alpha$ and sufficiently large $t$, one has $\sup b_t<\lambda$, and $\Lambda_t\leq\lambda$ holds if and only if
\[
 F_t(\lambda):=\kappa\int_0^\infty\frac{e^{-2s}}{\lambda-b_t(s)}\,\mu_t(ds)\leq1.
\]
The denominators are bounded below by a positive constant. Weak convergence on compact intervals and the tail bound give
\[
 F_t(\lambda)\longrightarrow F(\lambda):=\frac{\kappa}{\Gamma(\alpha)}\int_0^\infty\frac{e^{-2s}s^{\alpha-1}}{\lambda-b(s)}\,ds.
\]
Existence and uniqueness of the solution of \eqref{intrinsicroot}, the convergence $\Lambda_t\to\Lambda_{\mathrm{int}}$ and the strict bounds follow as in the proof of Proposition~\ref{prop:criticalconstant}, with $\kappa\Gamma(\alpha)^{-1}\int_0^\infty e^{-2s}s^{\alpha-1}ds=\kappa2^{-\alpha}$ in place of $g$.
\end{proof}
Replacing $1/k$ by $c/k$ in $w_{\mathrm{crit}}$, with $c>0$, replaces $b$ by $b/c$ in \eqref{intrinsicroot}. The constant is therefore intrinsic to the normalization of $w_{\mathrm{crit}}$.

\subsection{Verifiable mechanical criteria}
\subsubsection{A complementarity criterion without compactness}
\begin{proposition}[Test on a compact frequency interval]\label{prop:hautus}
Assume (HF) with $R>0$. Fix $0<\omega_*<\min(R,\sqrt{a_0})$. Then (CO) is equivalent to the existence of $C_*>0$ such that
\begin{equation}\label{hautus}
 \norm u_H^2\leq C_*\bigl(\norm{(A-\omega^2I)u}_H^2+\norm{D^{1/2}u}_H^2+\norm{Bu}_Y^2\bigr)
\end{equation}
for every $u\in D(A)$ and $\omega_*\leq|\omega|\leq R$.
\end{proposition}
\begin{proof}
If (CO) holds but \eqref{hautus} fails, take normalized $u_n\in D(A)$ and frequencies in the stated interval such that all three terms on the right tend to zero. Set $x_n=(u_n,i\omega_nu_n)$. Its mechanical norm is at least $\sqrt{a_0}$, while boundedness of $D,B$ gives
\[(i\omega_nI-\mathcal A_c)x_n=(0,(A-\omega_n^2I)u_n+i\omega_n(D+B^*B)u_n)\to0,\]
contradicting the uniform resolvent bound of $\mathcal A_c$.

Conversely, if (CO) fails, use Lemma~\ref{lem:gp} to obtain normalized approximate eigenvectors $x_n=(u_n,v_n)$ of $\mathcal A_c$. Dissipation gives $D^{1/2}v_n\to0$ and $Bv_n\to0$, hence $(i\omega_n I-\Am)x_n\to0$ and $|\omega_n|<R$ eventually by (HF). Write $f_n=i\omega_nu_n-v_n\to0$ in $V$ and $g_n=i\omega_nv_n+Au_n+(D+B^*B)v_n\to0$ in $H$. Thus
\[(A-\omega_n^2I)u_n=g_n+i\omega_nf_n-(D+B^*B)v_n\to0.\]
If $|\omega_n|<\omega_*$ along a subsequence, then $A-\omega_n^2I\geq(a_0-\omega_*^2)I$ implies $u_n,Au_n,v_n\to0$ and consequently $\norm{A^{1/2}u_n}\to0$, a contradiction. Hence $\omega_*\leq|\omega_n|<R$ eventually. The first relation and the dissipation estimates give $D^{1/2}u_n,Bu_n\to0$. From \eqref{hautus}, $u_n\to0$, then $Au_n\to0$, $\norm{A^{1/2}u_n}\to0$ and $v_n\to0$. Normalization is contradicted, proving (CO).
\end{proof}
Thus (HF) handles high frequencies and the remaining condition is a test involving only the physical operators over a compact band. Strict positivity of $A$ excludes the zero-frequency mechanical obstruction.

\subsubsection{Discrete spectrum and remaining modes}
\begin{proposition}\label{prop:compact}
If $A$ has compact resolvent and (HF) holds, then (CO) is equivalent to
\begin{equation}\label{modal}
 \ker(A-\omega^2I)\cap\ker D\cap\ker B=\{0\},\qquad\text{for all }\omega>0.
\end{equation}
\end{proposition}
\begin{proof}
A nonzero vector in the intersection gives an undamped mode of $\mathcal A_c$, excluding (CO). Conversely, if (CO) fails, normalized approximate eigenvectors of $\mathcal A_c$ satisfy $D^{1/2}v_n,Bv_n\to0$ and $(i\omega_n I-\Am)x_n\to0$. By (HF) the frequencies are bounded and by invertibility at zero they are bounded away from zero. Extract $\omega_n\to\omega\ne0$. The relation $\mathcal A_c x_n=i\omega_n x_n+o(1)$ bounds $x_n$ in graph norm. Compactness of $D(A)\times V\hookrightarrow V\times H$ yields a limit of norm one satisfying $v=i\omega u$, $Au=\omega^2u$, $Du=Bu=0$, contrary to \eqref{modal}.
\end{proof}
Without compactness, condition \eqref{modal} does not imply (CO). On $L^2(0,1)$ take $A$ multiplication by $1+s$, $B$ multiplication by $s$, and $D=0$. The operator $A$ has no eigenvalues and (HF) holds because the mechanical generator is bounded. Normalized functions supported in $(0,1/n)$ satisfy $(A-I)u_n\to0$ and $Bu_n\to0$. With $v_n=iu_n$, normalization gives approximate eigenvectors of $\mathcal A_c$ at frequency one. Condition (CO) fails and \eqref{fail} applies. The compact-band criterion detects this continuous-spectrum obstruction.

\subsubsection{Strict complementarity example}
The following example shows that memory can supply the missing observation. On $H=\ell^2(\mathbb N)$ let $Ae_n=n^2e_n$, $De_1=0$, $De_n=e_n$ for $n\geq2$, and $Bu=(u,e_1)$ with values in $\mathbb C$. The viscous mechanics preserves its first mode. On the orthogonal complement, $D=I$, and the Lyapunov estimate in the applications section gives uniform exponential stability. The first block has uniformly bounded resolvent for $|\omega|\geq2$, so (HF) holds. As $D+B^*B=I$, (CO) holds as well. The memory controls the first mode while simultaneously imposing saturation.

\section{Applications and limits of transfer}\label{sec:applications}
\subsection{Applications to kernels and mechanical systems}
In the applications to kernels below, the semigroup estimates are those of Theorem~\ref{thm:main} and its corollaries. They hold under (HF) and (CO).
\subsubsection{Examples of admissible diffusive measures}
\paragraph{Non-tempered Caputo memory}
For $0<\alpha<1$, the kernel $k(t)=t^{-\alpha}/\Gamma(1-\alpha)$ has diffusive measure $d\nu(\xi)=(\sin(\pi\alpha)/\pi)\xi^{\alpha-1}d\xi$. Conditions (H1)--(H2) hold. Corollary~\ref{cor:poly} gives the exact threshold $\alpha/2$ and the power profile \eqref{polyfinal}. No arbitrarily strong weight on initial memory alone can improve the energy order $t^{-\alpha}$ over the full initial-data space. For zero initial memory, \eqref{pureexact} gives $\norm{T(t)\iota}^2\sim\gamma\norm{BA^{-1/2}}^2(2t)^{-\alpha}/\Gamma(1-\alpha)$.

\paragraph{Kernels regular at the initial time}
For $\alpha>0$, $k(t)=(1+t)^{-\alpha}$ is completely monotone with measure $d\nu(\xi)=\xi^{\alpha-1}e^{-\xi}d\xi/\Gamma(\alpha)$. Its distribution function satisfies (H2) with $c_\nu=1/\Gamma(\alpha)$ and $L\equiv1$, and (H1) follows from finiteness of the measure. This includes the integrable kernels, $\alpha>1$, and the critical case $\alpha=1$. Under (HF) and (CO), the squared-norm order for polynomial weights is $(1+t)^{-\min(2\theta,\alpha)}$, and the purely mechanical squared norm is asymptotic to $\gamma\norm{BA^{-1/2}}^2(1+2t)^{-\alpha}$.

\paragraph{High-frequency perturbations of the measure}
The result persists when the Caputo density is modified away from zero, provided (H1) is preserved. One may in particular add any positive measure supported in $[\varepsilon_0,\infty)$, $\varepsilon_0>0$, with finite $(1+\xi)^{-1}$ moment. The optimal orders and threshold do not change. For a finite positive sum of non-tempered fractional kernels, the smallest order governs (H2) because it determines the leading distribution at zero.

\paragraph{Purely atomic diffusive spectrum}
For $\alpha>0$, set $\xi_n=1/n$, $a_n=n^{-\alpha}-(n+1)^{-\alpha}>0$ and $\nu=\sum_{n\geq1}a_n\delta_{\xi_n}$. The measure is finite, and for $0<r<1$,
\[N_\nu(r)=\sum_{n\geq\lceil1/r\rceil}a_n=\lceil1/r\rceil^{-\alpha}\sim r^\alpha.\]
Thus $c_\nu=\alpha$, $L\equiv1$, and $k(t)=\sum_{n\geq1}a_ne^{-t/n}\sim\Gamma(1+\alpha)t^{-\alpha}$. Theorem~\ref{thm:main} and the exact polynomial and mechanical constants apply to this infinite collection of exponential relaxations without an absolutely continuous component.

\subsubsection{Coercive viscous damping}
If $(Dv,v)\geq d_0\norm v^2$ for $d_0>0$, (HF) and (CO) hold. For the viscous mechanics use
\[\mathcal E_\varepsilon=\tfrac12(\norm{A^{1/2}u}^2+\norm v^2)+\varepsilon\Reop(u,v)_H+\tfrac\varepsilon2(Du,u)_H.\]
For small positive $\varepsilon$ it is equivalent to the mechanical energy by strict positivity of $A$ and boundedness of $D$. Differentiation gives
\[\mathcal E_\varepsilon'=-(Dv,v)+\varepsilon\norm v^2-\varepsilon\norm{A^{1/2}u}^2.\]
Choose $0<\varepsilon<d_0$ sufficiently small to obtain exponential decay. The same argument applies to $D+B^*B$. Thus Theorem~\ref{thm:main} applies to every nonzero bounded $B$, without commutation. Examples include strictly positive beam and plate realizations with coercive internal viscous damping.

\subsubsection{Wave equation with localized viscous damping under GCC}
Let $\Omega$ be a bounded domain with smooth boundary and consider homogeneous Dirichlet conditions and zero initial memory in
\[\frac{\partial^2u}{\partial t^2}-\Delta u+a(x)\frac{\partial u}{\partial t}+\gamma b(x)\int_0^t k(t-s)\frac{\partial u}{\partial t}(s,x)\,ds=0.\]
For general initial memory add $\gamma\sqrt b\,J(S_\nu(t)q_0)$. Take $H=Y=L^2(\Omega)$, $A=-\Delta_D$ the Dirichlet Laplacian with domain $H^2(\Omega)\cap H_0^1(\Omega)$, $D$ multiplication by $a$ and $B$ multiplication by $\sqrt b$, with $a,b\in L^\infty(\Omega)$ nonnegative and $b$ nonzero. Assume that there exists $a_*\in C^\infty(\overline\Omega)$ with $0\leq a_*\leq a$ almost everywhere such that the region $\{a_*>0\}$ satisfies the geometric control condition (GCC) of Bardos, Lebeau and Rauch \cite{blr}. Assume also that no geodesic has contact of infinite order with the boundary. For a nonnegative $\beta\in L^\infty(\Omega)$, let $\mathcal G_\beta(u,v)=(v,\Delta u-\beta v)$ denote the generator of the wave equation damped by $\beta$ on $H_0^1(\Omega)\times L^2(\Omega)$. By Lebeau's theorem \cite{lebeau}, the semigroup generated by $\mathcal G_{a_*}$ is exponentially stable. This property extends to $a$. Indeed, otherwise Lemma~\ref{lem:gp} provides normalized approximate eigenvectors $U_n=(u_n,v_n)$ of $\mathcal G_a$ along the imaginary axis. Dissipativity yields $\norm{\sqrt a\,v_n}_{L^2}\to0$. Since $0\leq a_*\leq a$, we have
\[
 \norm{(a-a_*)v_n}_{L^2}^2\leq\norm a_{L^\infty}\norm{\sqrt a\,v_n}_{L^2}^2\to0.
\]
Thus the same sequence consists of approximate eigenvectors of $\mathcal G_{a_*}$, contradicting its exponential stability. This implies (HF), and also (CO): failure of (CO) would supply approximate eigenvectors of $\mathcal A_c$ with $Bv_n\to0$, hence approximate eigenvectors of $\Am$, contrary to its exponential stability. Theorem~\ref{thm:main} applies even when the supports of $a$ and $b$ differ. Caputo memory yields the threshold $\alpha/2$, and a finite positive fractional sum gives half of its smallest order.

\subsubsection{A PDE with strict complementarity and noncommuting damping}
In the preceding example the mechanics alone is exponentially stable. We now give a PDE for which memory is necessary for stability. Let $\Omega\subset\mathbb R^d$ be a bounded connected domain with smooth boundary. Take $H=Y=L^2(\Omega)$, $A=-\Delta_D$, and let $\lambda_1>0$ be its first eigenvalue, $\varphi_1$ a normalized eigenfunction strictly positive in $\Omega$, and $P_1$ the orthogonal projector onto $\mathbb C\varphi_1$. For $d_0>0$ and nonnegative, nonconstant $b\in C^\infty(\overline\Omega)$ positive on a nonempty open set, set the following operators, which are bounded on $L^2(\Omega)$ since $b$ is bounded on $\overline\Omega$:
\[D=d_0(I-P_1)\qquad\text{and}\qquad Bu=\sqrt b\,u.\]
With zero initial memory the model is
\begin{equation}\label{pdecomp}
 \frac{\partial^2u}{\partial t^2}-\Delta u+d_0(I-P_1)\frac{\partial u}{\partial t}+\gamma b(x)\int_0^t k(t-s)\frac{\partial u}{\partial t}(s,x)\,ds=0,
\end{equation}
with homogeneous Dirichlet conditions. For arbitrary initial memory, the term $\gamma B^*J(S_\nu(t)q_0)$ is added. Viscous damping is nonlocal and degenerate: the mechanical system without memory preserves the first mode and is not exponentially stable.

To verify (HF), decompose the mechanics into the first eigenspace and its orthogonal complement. On the complement, $D=d_0I$ and the preceding Lyapunov argument gives uniform exponential stability. On the first mode, the conservative matrix has frequencies $\pm\sqrt{\lambda_1}$ and uniformly bounded resolvent for $|\omega|\geq R>\sqrt{\lambda_1}$. Orthogonality in energy proves (HF). To verify (CO), we use the compactness of the resolvent of $A$. If $Au=\omega^2u$ and $Du=0$, then $u=c\varphi_1$. But $\norm{B\varphi_1}^2=\int_\Omega b|\varphi_1|^2dx>0$. Criterion \eqref{modal} gives (CO). Moreover $B^*B$ is multiplication by $b$. If it commuted spectrally with $A$, it would preserve the simple first eigenspace, so $b\varphi_1=c\varphi_1$ would imply that $b$ is constant almost everywhere, a contradiction.

Theorem~\ref{thm:main} applies to \eqref{pdecomp} although the viscous mechanics alone is not exponentially stable. Memory controls the remaining conservative mode and imposes saturation. Its exact purely mechanical constant is $\gamma\norm{\sqrt b(-\Delta_D)^{-1/2}}^2$, equivalently
\[\gamma\sup_{u\in H_0^1(\Omega)\setminus\{0\}}\frac{\int_\Omega b|u|^2dx}{\int_\Omega|\nabla u|^2dx}.\]

\subsection{Obstructions to transfer: tempering and high frequencies}
Hypothesis (H2) excludes tempered kernels, whose diffusive measure has a spectral gap. We show that transfer of the autonomous profile then fails in general.
\subsubsection{Tempered autonomous profile}
For $\lambda>0$ and $0<\alpha<1$, set
\[k_{\alpha,\lambda}(t)=\frac{e^{-\lambda t}t^{-\alpha}}{\Gamma(1-\alpha)}\qquad\text{and}\qquad
\nu_{\alpha,\lambda}(d\xi)=\frac{\sin(\pi\alpha)}{\pi}(\xi-\lambda)^{\alpha-1}\mathbf1_{\{\xi>\lambda\}}d\xi.\]
Its Stieltjes transform is $(z+\lambda)^{\alpha-1}$ for $\Reop z>-\lambda$, with the principal branch. Write $\mathfrak D_{\alpha,\lambda}u=k_{\alpha,\lambda}*u_t$ for the Caputo-type memory operator with the exponentially tempered kernel used here. For every admissible weight, \eqref{rho} yields $\rho_w(t)\leq e^{-2\lambda t}$. For $\theta\geq0$, consider the admissible weight defined by $w(\xi)=1$ for $0<\xi\leq\lambda$ and $w(\xi)=(1+(\xi-\lambda)^{-1})^{2\theta}$ for $\xi>\lambda$. Shifting the variable and using Lemma~\ref{lem:poly} gives
\begin{equation*}
 c_\theta e^{-2\lambda t}(1+t)^{-2\theta}\leq\rho_w(t)\leq C_\theta e^{-2\lambda t}(1+t)^{-2\theta}.
\end{equation*}
Condition (H1) still holds, but (H2) fails since $\inf\operatorname{supp}\nu_{\alpha,\lambda}=\lambda>0$.

\subsubsection{Scalar oscillator}
For $d,\omega_0,\lambda>0$, consider the scalar equation
\[\frac{\mathrm d^2u}{\mathrm dt^2}+d\,\frac{\mathrm du}{\mathrm dt}+\omega_0^2u+\gamma\mathfrak D_{\alpha,\lambda}u=0.\]
This equation is the case $H=Y=\mathbb C$, $A=\omega_0^2$, $D=d$, $B=1$ and $\nu=\nu_{\alpha,\lambda}$ of \eqref{sys}, with generator $\G$ and spaces $\X$, $\X_w$ defined as in Section~\ref{sec:framework}. The characteristic function is
\begin{equation}\label{eq:char}
 F_{\alpha,\lambda}(z)=z^2+dz+\omega_0^2+\gamma z(z+\lambda)^{\alpha-1}.
\end{equation}
\begin{proposition}\label{prop:obst}
There is an eigenvalue $z_\lambda\in(-\lambda,0)$ of the diffusive generator. For every admissible weight there is a constant $c_*>0$, independent of $w$, such that
\[\norm{T(t)}_{\Lop(\X_w,\X)}\geq c_*e^{z_\lambda t}.\]
Direct transfer is therefore impossible for every admissible weight, even though the reference mechanical system is exponentially stable.
\end{proposition}
\begin{proof}
We have $F_{\alpha,\lambda}(0)=\omega_0^2$ and $F_{\alpha,\lambda}(z)\to-\infty$ as $z\downarrow-\lambda$ from the right. Continuity yields a root. The vector $(1,z_\lambda,z_\lambda/(z_\lambda+\xi))$ lies in the generator domain and satisfies the eigenvalue equation. It need not belong to the weighted space. To avoid this issue put $z=z_\lambda$ and use the continuous linear functional on $\X$,
\[\ell(u,v,q)=-\frac{\omega_0^2}{z}u+v-\gamma\int\frac{q(\xi)}{z+\xi}d\nu.\]
By \eqref{eq:char}, $\ell(\G U)=z\ell(U)$ on the domain. Thus $\ell(T(t)U)=e^{zt}\ell(U)$ for every $U\in\X$. The datum $(0,1,0)$ has norm one in every weighted space and $\ell(0,1,0)=1$. This gives the bound with $c_*=1/\norm\ell_{\X'}$. Since $z> -\lambda$, upper comparison with $\rho_w(t)\leq e^{-2\lambda t}$ is impossible.
\end{proof}

\subsubsection{Asymptotics of the induced mode}
\begin{proposition}
As $\lambda\downarrow0$, every real root $z_\lambda\in(-\lambda,0)$ satisfies
\begin{equation*}
 z_\lambda=-\lambda+\left(\frac{\gamma}{\omega_0^2}\right)^{1/(1-\alpha)}\lambda^{1/(1-\alpha)}(1+o(1)).
\end{equation*}
\end{proposition}
\begin{proof}
Put $\delta_\lambda=z_\lambda+\lambda\in(0,\lambda)$. Then
\[\omega_0^2+d(-\lambda+\delta_\lambda)+(-\lambda+\delta_\lambda)^2=\gamma(\lambda-\delta_\lambda)\delta_\lambda^{\alpha-1}.\]
The left side tends to $\omega_0^2>0$, so $\delta_\lambda^{1-\alpha}\leq C\lambda$, giving $\delta_\lambda=o(\lambda)$. Substitution yields $\delta_\lambda^{1-\alpha}=\gamma\lambda(1+o(1))/\omega_0^2$.
\end{proof}

\subsubsection{Extension to singular densities}
The same mechanism holds for general singular densities at the edge of the spectrum. Suppose $\nu_\lambda(d\xi)=h(\xi-\lambda)\mathbf1_{\{\xi>\lambda\}}d\xi$ with $h(r)\sim c_hr^{\beta-1}$ near zero, $c_h>0$, $0<\beta<1$, and $\int h(r)/(1+r)dr<\infty$. Its Stieltjes transform $\widehat k_\lambda(z)=\int(z+\xi)^{-1}\nu_\lambda(d\xi)$ satisfies, for $0<\delta<1$,\[\widehat k_\lambda(-\lambda+\delta)=\int_0^\infty\frac{h(r)}{r+\delta}dr\sim\frac{c_h\pi}{\sin(\pi\beta)}\delta^{\beta-1}.\]
Indeed, we split the integral near zero and beyond a fixed threshold. In the first integral use $r=\delta s$ and $\int_0^\infty s^{\beta-1}(1+s)^{-1}ds=\pi/\sin(\pi\beta)$. The second stays bounded. The characteristic function again has a root in $(-\lambda,0)$, and the preceding scalar argument gives
\[\delta_\lambda\sim\left(\frac{\gamma c_h\pi}{\omega_0^2\sin(\pi\beta)}\right)^{1/(1-\beta)}\lambda^{1/(1-\beta)}.\]
If the density itself depends on $\lambda$, additional uniform asymptotic assumptions are required.

\subsubsection{High-frequency obstruction with or without tempering}
The (HF) part of Lemma~\ref{lem:obstruction} uses only (H1), hence applies also to positive tempering. In particular, if $D=0$ and $A$ is unbounded, the spectral theorem supplies normalized mechanical approximate eigenvectors of arbitrarily high frequencies. Indeed, let $E_A$ be the spectral measure of $A$ and choose $\mu_n\in\sigma(A)$ with $\mu_n\to\infty$. The range of $E_A((\mu_n-1,\mu_n+1))$ is nonzero, and we pick $u_n$ of norm one in it. Set $\omega_n=\sqrt{\mu_n}$ and $y_n=(u_n,i\omega_nu_n)$. Then $\norm{(A-\omega_n^2I)u_n}\leq1$ and $\norm{y_n}_\Hc\geq\omega_n$, so that $x_n=y_n/\norm{y_n}_\Hc$ satisfies
\[
 \norm{(i\omega_nI-\Am)x_n}_\Hc=\frac{\norm{(A-\omega_n^2I)u_n}_H}{\norm{y_n}_\Hc}\leq\frac1{\omega_n}\longrightarrow0.
\]
This construction uses only spectral projections, and therefore covers continuous spectra. Boundedness of $B$ and $\widehat k(i\omega)\to0$ imply \eqref{fail}, even for a measure with positive spectral gap. The obstruction persists for $B=I$.

\section{Conclusion and outlook}\label{sec:conclusion}
We have characterized two-sided decay transfer for abstract second-order systems with bounded memory observation and non-tempered completely monotone kernels of regular variation index $-\alpha$, $\alpha>0$. Under the mechanical conditions (HF) and (CO), the optimal squared-norm profile is $\rho_w(t)+k(1+t)$, uniformly over admissible weights. The operator-norm asymptotic decomposition identifies the inherited and mechanically generated contributions and yields exact constants in the two dominance regimes and at the critical polynomial threshold when the slowly varying factor has a positive finite limit. The intrinsic critical weight removes the dependence of the normalized critical constant on the slowly varying factor, thereby restoring convergence even when the polynomial critical weight does not admit a normalized limit. The critical and tempered counterexamples establish the structural limits of transfer.

Further questions concern critical asymptotics for other weights with oscillating slowly varying factors, unbounded observations, kernels outside regular variation, and prepared initial data cancelling the leading memory contribution near zero.

\end{document}